\documentclass[11 pt]{amsart}
\usepackage{amssymb,amsmath,amsthm,amsbsy,mathrsfs}
\usepackage[all]{xy}
\usepackage{color}
\usepackage[dvipsnames]{xcolor}
\usepackage{hyperref}
\usepackage{tikz-cd}
\usepackage{quiver}
\usepackage{enumitem}
\usepackage{mathtools}

\makeatletter
\def\l@subsection{\@tocline{2}{0pt}{2.5pc}{5pc}{}}
\makeatother

\newcommand{\comment}[1]{}

\numberwithin{equation}{section}

\newtheorem{Thm}{Theorem}[section]
\newtheorem{Prop}[Thm]{Proposition}
\newtheorem{Lemma}[Thm]{Lemma}

\newtheorem*{Thm*}{Theorem}

\theoremstyle{definition}
\newtheorem{Def}[Thm]{Definition}

\theoremstyle{remark}
\newtheorem{Remark}[Thm]{Remark}

\newcommand{\defeq}{:=}

\renewcommand{\tilde}[1]{\widetilde{#1}}
\renewcommand{\hat}[1]{\widehat{#1}}

\DeclareMathOperator{\Hom}{Hom}
\DeclareMathOperator{\id}{id}

\DeclareMathOperator{\im}{im}

\DeclareMathOperator{\mult}{mult}

\DeclareMathOperator{\pr}{pr}

\DeclareMathOperator{\Pair}{Pair}

\DeclareMathOperator{\Proj}{Proj}

\newcommand{\rras}{\rightrightarrows}
\newcommand{\xra}[1]{\xrightarrow{#1}}

\newcommand{\hra}{\hookrightarrow}

\newcommand{\Ra}{\Rightarrow}

\newcommand{\fg}{\mathfrak{g}}
\newcommand{\fh}{\mathfrak{h}}

\newcommand{\cG}{\mathcal{G}}
\newcommand{\cH}{\mathcal{H}}

\newcommand{\cT}{\mathcal{T}}

\newcommand{\LB}[1]{\left[ #1 \right]}
\newcommand{\IP}[1]{\left( #1 \right)}

\allowdisplaybreaks

\title{On The Morita Transfer of Quasi-Poisson Structures}

\author{Tianhao Ye}
\address{Instituto de Matem\'atica Pura e Aplicada,
Estrada Dona Castorina 110, Rio de Janeiro, 22460-320, Brazil }
\email{tianhaoye1729@gmail.com}

\begin{document}

\begin{abstract}
We provide an explicit, computable framework for the Morita transfer of quasi-Poisson structures, refining the results on Morita transfer of quasi-Poisson structures previously established in \cite{BCLX22}. Specifically, we derive concrete formulae for the associated morphisms of graded Lie $2$-algebras and relevant homotopies. This explicit construction gives a precise description of the transferred quasi-Poisson structures along Morita morphisms of Lie groupoids.
\end{abstract}

\maketitle
\setcounter{tocdepth}{2}
\tableofcontents

\section{Introduction}
Quasi-Poisson groupoids, introduced in \cite{ILX12} as a natural generalization of Poisson groupoids and later understood as $1$-shifted differentiable Poisson stacks \cite{Saf21}, have emerged as fundamental objects in Poisson geometry \cite{CLL24,BCLX22,ILX12,Saf21}. A central result on quasi-Poisson groupoids is the Morita invariance of quasi-Poisson structures established in \cite{BCLX22}, demonstrating that a gauge equivalence class of quasi-Poisson structures can be transferred between Morita equivalent Lie groupoids.

While \cite[Remark~2.6]{BCLX22} indicates how the relevant maps and homotopies can be described explicitly in terms of a connection, local sections, and a partition of unity, the resulting transfer construction relies on a graded geometric approach and is not presented in a direct, readily computable form. In this paper, we make these constructions explicit. Specifically, we derive concrete formulae for the transferred quasi-Poisson structures, the associated morphisms of graded Lie $2$-algebras, and the homotopies between them. These explicit results will play a crucial role in our upcoming work on $1$-shifted coisotropic structures in the quasi-Poisson setting, providing the necessary computational tools to prove their Morita invariance.

The paper is organized as follows. In section~\ref{Section2}, we review the preliminaries on quasi-Poisson groupoids, Morita equivalences of Lie groupoids, and graded Lie $2$-algebras within the framework of $L_{\infty}$-algebras. In section~\ref{Section3}, we present the explicit transfer procedure for quasi-Poisson structures along Morita morphisms of Lie groupoids, culminating in our main result, Theorem~\ref{Thm:MoritaTransferOfQuasiPoissonStructures}, and conclude with a remark on the nondegenerate case.

We also note that during the preparation of this manuscript, a preprint by Brahic \cite{Bra26} appeared on arXiv, featuring constructions similar to some of those presented here. The two works were developed independently, and these shared constructions serve distinct purposes in each paper.

\bigskip

\noindent\emph{Acknowledgements.} We thank Henrique Bursztyn for his comment on this manuscript. Tianhao Ye is supported by CNPq.

\bigskip

\noindent\emph{Notation and conventions.} Throughout this paper, we adopt the following basic notation and conventions unless otherwise specified:
\begin{itemize}[itemsep=1ex]
    \item For a smooth manifold $M$, $\LB{\cdot,\cdot}_{M}$ denotes the Schouten bracket for multivector fields on $M$.
    
    \item For a Lie groupoid $\cG\rras M$, $s_{\cG},t_{\cG},m_{\cG},\epsilon_{\cG},i_{\cG}$ denote the source map, the target map, the multiplication map, the unit map, and the inverse map, respectively. We frequently use the shorthands $g^{-1}=i_{\cG}(g)$, $1_{x}=\epsilon_{\cG}(x)$, and $g_{1}g_{2}=g_{1}\cdot g_{2}=m_{\cG}(g_{1},g_{2})$ for $g\in\cG$, $x\in M$, and $(g_{1},g_{2})\in\cG^{(2)}$. $A_{\cG}=\ker(ds_{\cG})|_{M}\to M$ denotes the associated Lie algebroid of $\cG$, with its anchor map denoted by $\rho_{\cG}$ and the Schouten bracket on $\Gamma(\wedge^{\bullet}A_{\cG})$ by $\LB{\cdot,\cdot}_{A_{\cG}}$. Denote by $\pr_{A_{\cG}}$ the projection
    \[
        \pr_{A_{\cG}}\colon\epsilon_{\cG}^{*}T\cG=A_{\cG}\oplus(d\epsilon_{\cG})(TM)\to A_{\cG}.
    \]
    For an arrow $g\in\cG$ with source $x$ and target $y$, right and left translations by $g$ are denoted by $R_{g}^{\cG}\colon s_{\cG}^{-1}(y)\to s_{\cG}^{-1}(x)$ and $L_{g}^{\cG}\colon t_{\cG}^{-1}(x)\to t_{\cG}^{-1}(y)$, respectively. In particular, for any $u\in T\cG$ and $v\in TM$, we have $u^{-1}=(di_{\cG})(u)$ and $1_{v}=(d\epsilon_{\cG})(v)$.
    
    \item Given a Lie groupoid $\cG\rras M$ and a multisection $a\in\Gamma(\wedge^{\bullet}A_{\cG})$, its left translation $a^{l}$ and right translation $a^{r}$ are the multivector fields on $\cG$ defined at each $g\in\cG$ by
    \begin{align*}
        a^{l}|_{g}&=\IP{-(dL_{g}^{\cG})_{1_{s_{\cG}(g)}}\circ(di_{\cG})_{1_{s_{\cG}(g)}}}_{*}\IP{a|_{s_{\cG}(g)}},\\
        a^{r}|_{g}&=\IP{(dR_{g}^{\cG})_{1_{t_{\cG}(g)}}}_{*}\IP{a|_{t_{\cG}(g)}}.
    \end{align*}
    Note the minus sign in our convention for the left translation.
    
    \item A Lie groupoid morphism from $\cH\rras N$ to $\cG\rras M$ is denoted by a pair $(\Phi,\phi)$, where $\Phi\colon\cH\to\cG$ and $\phi\colon N\to M$. The induced Lie algebroid morphism $(A_{\cH}\Ra N)\to(A_{\cG}\Ra M)$ is denoted by $(\tilde{\phi},\phi)$.
    
    \item For a surjective submersion $\phi\colon N\to M$ and a Lie groupoid $\cG\rras M$, $\cG[N]\rras N$ denotes the pullback groupoid over $N$ (along $\phi$) and $A_{\cG}[N]\Ra N$ denotes the pullback algebroid over $N$ (along $\phi$).

    \item For a Lie groupoid $\cG\rras M$ and $k\geq-1$, $\cT_{\mult}^{k}\cG$ denotes the space of multiplicative $(k+1)$-vector fields on $\cG$ and we set $\Sigma^{k}(A_{\cG})=\Gamma(\wedge^{k+1}A_{\cG})$. We also write $\cT_{\mult}^{\bullet}\cG=\oplus_{k\geq-1}\cT_{\mult}^{k}\cG$ and $\Sigma^{\bullet}(A_{\cG})=\oplus_{k\geq-1}\Sigma^{k}(A_{\cG})$.

    \item For a Lie groupoid $\cG\rras M$, $k\geq-1$, and $X\in\cT_{\mult}^{k}\cG$, we let $\delta_{X}\colon\Sigma^{\bullet}(A_{\cG})\to\Sigma^{\bullet+k}(A_{\cG})$ denote the map determined by the property
    \[
        \delta_{X}(a)^{r}=\LB{X,a^{r}}_{\cG},\quad\forall a\in\Sigma^{\bullet}(A_{\cG}).
    \]
    We also define the operation
    \[
        X\triangleright_{\cG}a=-(-1)^{|X|_{\cT_{\mult}^{\bullet}\cG}}\delta_{X}(a),\quad\forall X\in\cT_{\mult}^{\bullet}\cG,\forall a\in\Sigma^{\bullet}(A_{\cG}).
    \]
    Furthermore, $d_{\cG}\colon\Sigma^{\bullet}(A_{\cG})\to\cT_{\mult}^{\bullet}\cG$ denotes the map given by
    \[
        d_{\cG}(a)=a^{r}-a^{l},\quad\forall a\in\Sigma^{\bullet}(A_{\cG}).
    \]
\end{itemize}

\section{Preliminaries}\label{Section2}
In this section, we briefly recall some basic facts regarding graded Lie $2$-algebras and quasi-Poisson groupoids. We assume the reader is familiar with the general theory of $L_{\infty}$-algebras, Lie groupoids, and Lie algebroids. For detailed accounts of $L_{\infty}$-algebras, we refer to \cite{CLL24,CS24,KS24,Man22}, and for comprehensive introductions to Lie groupoids and Lie algebroids, see \cite{CFM21,DZ05,ILX12,Mei17}. 

Since various sign conventions for $L_{\infty}$-algebras and quasi-Poisson groupoids exist in the literature, we clarify our choices here. For $L_{\infty}$-algebras, we adopt the convention in \cite{Man22}. For quasi-Poisson groupoids, we follow the convention established in \cite{ILX12}.

\subsection{Quasi-Poisson groupoids}We begin by recalling the definitions of quasi-Poisson groupoids and Morita equivalences of Lie groupoids and quasi-Poisson groupoids. For further background and details, we refer the reader to \cite{BCLX22,CLL24,HO20,ILX12,May25}.

\begin{Def}
A \emph{quasi-Poisson groupoid} is a triple $(\cG\rras M,\pi,\chi)$, where $\pi\in\cT_{\mult}^{1}(\cG)$ is multiplicative and $\chi\in\Sigma^{2}(A_{\cG})$, such that
\[
    \frac{1}{2}\LB{\pi,\pi}_{\cG}=\chi^{r}-\chi^{l}\quad\text{and}\quad\LB{\pi,\chi^{r}}_{\cG}=0.
\]
In this case, we also say that $\cG\rras M$ is endowed with the quasi-Poisson structure $(\pi,\chi)$.
\end{Def}

Here, recall that $\cT_{\mult}^{1}(\cG)$ denotes the space of multiplicative bivector fields on $\cG$, while $\Sigma^{2}(A_{\cG})$ denotes the space of trisections of $A_{\cG}$ over $M$. We are mainly interested in transferring quasi-Poisson structures along Morita morphisms of Lie groupoids.

\begin{Def}
A \emph{Morita morphism} (also known as a \emph{hypercover}) is a morphism of Lie groupoids $(\Phi,\phi)\colon(\cH\rras N)\to(\cG\rras M)$ such that $\phi$ is a surjective smooth submersion and $\cH\rras N$ is isomorphic to the pullback groupoid $\cG[N]\rras N$ along $\phi$. A \emph{Morita equivalence} between two Lie groupoids $\cG_{1}\rras M_{1}$ and $\cG_{2}\rras M_{2}$ is a diagram of the form
\begin{equation*}
    \begin{tikzcd}
	   & {(\cH\rras N)} & \\
	   {(\cG_{1}\rras M_{1})} && {(\cG_{2}\rras M_{2})}
	   \arrow["{(\Phi_{2},\phi_{2})}"{description}, from=1-2, to=2-1]
	   \arrow["{(\Phi_{1},\phi_{1})}"{description}, from=1-2, to=2-3]
    \end{tikzcd}
\end{equation*}
with both $(\Phi_{1},\phi_{1})$ and $(\Phi_{2},\phi_{2})$ being Morita morphisms.
\end{Def}

\begin{Remark}
In the literature, Morita equivalence is sometimes defined using the weaker notion of an \emph{essential equivalence} (referred to as a \emph{Morita map} in works such as \cite{HO20}). As explained in \cite[Remark~5.2]{May25}, the definition of Morita equivalence adopted here is equivalent to the one based on essential equivalences.
\end{Remark}

Throughout this paper, whenever we consider a Morita morphism $(\Phi,\phi)\colon(\cH\rras N)\to(\cG\rras M)$, we identify $\cH$ with $\cG[N]$.

\subsection{Graded Lie $2$-algebras}Graded Lie $2$-algebras, a special class of $L_{\infty}$-algebras, serve as the primary algebraic framework for our discussion of quasi-Poisson structures.
\begin{Def}\label{Def:GradedLie2Algebra}
\begin{enumerate}[label={\upshape(\alph*)}, leftmargin=*]
    \item A \emph{graded Lie $2$-algebra} is an $L_{\infty}$-algebra $(L,\{\ell_{n}\}_{n\geq1})$ with $\ell_{n}=0$ for all $n\geq3$ such that
    \begin{itemize}
        \item[(a.1)] $L=\fh\oplus\fg$ for two graded vector subspaces $\fh$ and $\fg$;
        \item[(a.2)] $\ell_{1}(\fh)\subset\fg$ and $\ell_{1}(\fg)=\{0\}$;
        \item[(a.3)] $\ell_{2}(\fg\wedge\fg)\subset\fg$, $\ell_{2}(\fg\wedge\fh)\subset\fh$, and $\ell_{2}(\fh\wedge\fh)=\{0\}$.
    \end{itemize}
    In this setting, we also introduce the notation
    \[
        d=\ell_{1}|_{\fh}\colon\fh\to\fg,\LB{\cdot,\cdot}=\ell_{2}|_{\fg\wedge\fg}\colon\fg\wedge\fg\to\fg,\quad\text{and}\quad\cdot\triangleright\cdot=\ell_{2}|_{\fg\wedge\fh}\colon\fg\wedge\fh\to\fh
    \]
    and denote the graded Lie $2$-algebra by $(\fh\xra{d}\fg,\LB{\cdot,\cdot},\triangleright)$.
    
    \item Let $(\fh\xra{d}\fg,\LB{\cdot,\cdot},\triangleright)$ and $(\fh'\xra{d'}\fg',\LB{\cdot,\cdot}',\triangleright')$ be two graded Lie $2$-algebras. A \emph{morphism of graded Lie $2$-algebras} from $(\fh\xra{d}\fg,\LB{\cdot,\cdot},\triangleright)$ to $(\fh'\xra{d'}\fg',\LB{\cdot,\cdot}',\triangleright')$ is a sequence of maps $\{f_{n}\}_{n\geq1}$ with
    \[
        f_{n}\in\Hom_{k}^{1-n}((\fh\oplus\fg)^{\wedge n},\fh'\oplus\fg'),\quad\forall n\geq1,
    \]
    such that $\{f_{n}\}_{n\geq1}$ constitutes an $L_{\infty}$-morphism, $f_{n}=0$ for all $n\geq3$, and
    \[
        f_{1}(\fh)\subset\fh',f_{1}(\fg)\subset\fg',f_{2}(\fg\wedge\fg)\subset\fh',f_{2}(\fh\wedge(\fh\oplus\fg))=\{0\}.
    \]
    In this case, we denote such a morphism by
    \[
        f\colon(\fh\xra{d}\fg,\LB{\cdot,\cdot},\triangleright)\rightsquigarrow(\fh'\xra{d'}\fg',\LB{\cdot,\cdot}',\triangleright').
    \]
    
    \item Let
    \[
        f,g:(\fh\xra{d}\fg,\LB{\cdot,\cdot},\triangleright)\rightsquigarrow(\fh'\xra{d'}\fg',\LB{\cdot,\cdot}',\triangleright')
    \]
    be two morphisms of graded Lie $2$-algebras. We say that $f$ and $g$ are \emph{homotopic} if there exists a linear map $H\colon\fg\to\fh'$ of degree $(-1)$ such that
    \begin{align*}
        g_{1}(x)&=f_{1}(x)+d'(H(x)),\\
        g_{1}(u)&=f_{1}(u)+H(d(u)),\\
        g_{2}(x,y)&=f_{2}(x,y)+H([x,y])+(-1)^{(|x|_{\fg}+1)|y|_{\fg}}f_{1}(y)\triangleright' H(x)\\
        &\quad-(-1)^{|x|_{\fg}}f_{1}(x)\triangleright' H(y)-(-1)^{|x|_{\fg}}(d'(H(x)))\triangleright' H(y)
    \end{align*}
    for all $x,y\in\fg$ and all $u\in\fh$.
\end{enumerate}
\end{Def}

We remark that, upon spelling out the explicit formulae, one finds that the definition of graded Lie $2$-algebras in Definition~\ref{Def:GradedLie2Algebra} is completely equivalent to those found in the literature (e.g., \cite{CLL24}), up to an insertion of signs in the structure maps. Furthermore, when restricted to non-graded Lie $2$-algebras, our notion of homotopy between morphisms exactly coincides with the standard homotopy of $L_{\infty}$-morphisms introduced in \cite[Definition~6.3]{KS24}.

We will mainly focus on the graded Lie $2$-algebra constructed from the multisections of a Lie algebroid and the multiplicative multivector fields on its integrating Lie groupoid (see \cite[Proposition~2.7]{CLL24}).

\begin{Prop}
For any Lie groupoid $\cG\rras M$, we have
\[
    \IP{\Sigma^{\bullet}(A_{\cG})[1]\oplus\cT_{\mult}^{\bullet}\cG,d_{\cG},-\LB{\cdot,\cdot}_{\cG},\triangleright_{\cG}}
\]
is a graded Lie $2$-algebra.
\end{Prop}

\section{Explicit Transfer of quasi-Poisson structures}\label{Section3}
In this section, we provide explicit expressions for the Morita transfer of quasi-Poisson structures, making the implicit constructions from \cite{BCLX22} completely explicit.

Fix a surjective smooth submersion $\phi\colon N\to M$ and a Lie groupoid $\cG\rras M$. Let $(\Phi,\phi)\colon(\cG[N]\rras N)\to(\cG\rras M)$ denote the natural Lie groupoid morphism. We choose an Ehresmann connection for $\phi$, by which we mean a subbundle $H^{\nabla}$ of $TN$ such that $TN=H^{\nabla}\oplus\ker(d\phi)$. Such choice of $\nabla$ induces a bundle map
\[
    \nabla\colon\phi^{*}TM\to TN,\nabla_{x}(u)\defeq((d\phi)_{x}|_{H_{x}^{\nabla}})^{-1}(u),\quad\forall x\in N,\forall u\in T_{\phi(x)}M.
\]
Using the connection $\nabla$, for each $(x,g,x')\in\cG[N]$, we define a linear map
\begin{align*}
    j_{\nabla}|_{(x,g,x')}\colon T_{g}\cG&\to T_{(x,g,x')}\cG[N]=T_{x}N\times_{T_{\phi(x)}M}T_{g}\cG\times_{T_{\phi(x')}M}T_{x'}N,\\
    u&\mapsto((\nabla_{x}\circ(dt_{\cG})_{g})(u),u,(\nabla_{x'}\circ(ds_{\cG})_{g})(u)).
\end{align*}
The collection of maps $\{j_{\nabla}|_{(x,g,x')}\}_{(x,g,x')\in\cG[N]}$ constitutes a bundle map
\[
    j_{\nabla}\colon\Phi^{*}T\cG\to T\cG[N].
\]
Furthermore, for any $x\in N$, we define a linear map
\[
    i_{\nabla}|_{x}\colon A_{\cG}|_{\phi(x)}\to A_{\cG}[N]|_{x}=A_{\cG}|_{\phi(x)}\times_{T_{\phi(x)}M}T_{x}N,b\mapsto(b,(\nabla_{x}\circ\rho_{\cG}|_{\phi(x)})(b))
\]
which collectively defines a bundle map
\[
    i_{\nabla}\colon\phi^{*}A_{\cG}\to A_{\cG}[N].
\]
By taking the duals of $i_{\nabla}$ and $j_{\nabla}$, we obtain the following bundle maps over $\phi$:
\[
    \phi_{\nabla}\colon A_{\cG}[N]^{*}\xra{i_{\nabla}^{*}}\phi^{*}A_{\cG}^{*}\hra A_{\cG}^{*},\Phi_{\nabla}\colon T^{*}\cG[N]\xra{j_{\nabla}^{*}}\Phi^{*}T^{*}\cG\hra T^{*}\cG.
\]
It turns out that these dual maps give a Morita morphism.

\begin{Prop}\label{Prop:VBMoritaMap}
$\Phi_{\nabla}$ and $\phi_{\nabla}$ constitute a Morita morphism of Lie groupoids
\[
    (\Phi_{\nabla},\phi_{\nabla})\colon(T^{*}\cG[N]\rras A_{\cG}[N]^{*})\to(T^{*}\cG\rras A_{\cG}^{*}).
\]
\end{Prop}

\begin{proof}
It is straightforward to check that $(\Phi_{\nabla},\phi_{\nabla})$ is a groupoid morphism. We use the connection to give a canonical Lie groupoid isomorphism between $T^{*}\cG[N]$ and the pullback groupoid
\begin{align*}
    T^{*}\cG[A_{\cG}[N]^{*}]&=A_{\cG}[N]^{*}\times_{A_{\cG}^{*}}T^{*}\cG\times_{A_{\cG}^{*}}A_{\cG}[N]^{*}\\
    &=\big\{(\xi,\beta,\xi')\in A_{\cG}[N]^{*}|_{x}\times T_{g}^{*}\cG\times A_{\cG}[N]^{*}|_{x'}\colon\\
    &\qquad(x,g,x')\in\cG[N],\;\phi_{\nabla}|_{x}(\xi)=t_{T^{*}\cG}|_{g}(\beta),\;\phi_{\nabla}|_{x'}(\xi')=s_{T^{*}\cG}|_{g}(\beta)\big\}.
\end{align*}
This specific characterization will be used subsequently. Recall that we have the decomposition
\[
    TN=\ker(d\phi)\oplus\nabla(\phi^{*}TM)
\]
which induces the canonical identifications
\begin{align*}
    A_{\cG}[N]&=\phi^{*}A_{\cG}\times_{\phi^{*}TM}TN\\
    &=\phi^{*}A_{\cG}\times_{\phi^{*}TM}(\ker(d\phi)\oplus\nabla(\phi^{*}TM))\cong\phi^{*}A_{\cG}\oplus\ker(d\phi)
\end{align*}
and
\begin{align*}
    T\cG[N]&=TN\times_{\phi^{*}TM}T\cG\times_{\phi^{*}TM}TN\\
    &=(\ker(d\phi)\oplus\nabla(\phi^{*}TM))\times_{\phi^{*}TM}T\cG\times_{\phi^{*}TM}(\ker(d\phi)\oplus\nabla(\phi^{*}TM))\\
    &\cong(\ker(d\phi)\times T\cG\times\ker(d\phi))|_{\cG[N]}.
\end{align*}
More precisely, these identifications are realized by the bundle isomorphisms
\[
    \zeta\colon\phi^{*}A_{\cG}\oplus\ker(d\phi)\to A_{\cG}[N],Z\colon(\ker(d\phi)\times T\cG\times\ker(d\phi))|_{\cG[N]}\to T\cG[N]
\]
defined pointwise by
\begin{align*}
    \zeta_{x}\colon A_{\cG}|_{\phi(x)}\oplus\ker(d\phi)_{x}&\to A_{\cG}[N]|_{x}=A_{\cG}|_{\phi(x)}\times_{T_{\phi(x)}M}T_{x}N,\\
    (b,v)&\mapsto\IP{b,v+\nabla_{x}(\rho_{\cG}|_{\phi(x)}(b))},
\end{align*}
for all $x\in N$, and
\begin{align*}
    Z_{(x,g,x')}\colon\ker(d\phi)_{x}\times T_{g}\cG\times\ker(d\phi)_{x'}&\to T_{(x,g,x')}\cG[N],\\
    (v,u,v')&\mapsto\IP{v+\nabla_{x}((dt_{\cG})_{g}(u)),u,v'+\nabla_{x'}((ds_{\cG})_{g}(u))},
\end{align*}
for all $(x,g,x')\in\cG[N]$. It is evident that $\zeta$ and $Z$ are well-defined bundle isomorphisms. Consequently, taking their duals yields the isomorphisms
\[
    A_{\cG}[N]^{*}\cong\phi^{*}A_{\cG}^{*}\oplus(\ker(d\phi))^{*}\quad\text{and}\quad T^{*}\cG[N]\cong\IP{(\ker(d\phi))^{*}\times T^{*}\cG\times(\ker(d\phi))^{*}}|_{\cG[N]}.
\]
Using the first bundle isomorphism above, $T^{*}\cG[A_{\cG}[N]^{*}]$ can be reexpressed as
\begin{align*}
    T^{*}\cG[A_{\cG}[N]^{*}]&=A_{\cG}[N]^{*}\times_{A_{\cG}^{*}}T^{*}\cG\times_{A_{\cG}^{*}}A_{\cG}[N]^{*}\\
    &\cong\IP{\phi^{*}A_{\cG}^{*}\oplus(\ker(d\phi))^{*}}\times_{A_{\cG}^{*}}T^{*}\cG\times_{A_{\cG}^{*}}\IP{\phi^{*}A_{\cG}^{*}\oplus(\ker(d\phi))^{*}}.
\end{align*}
Let $\tilde{\phi}_{\nabla}$ denote the composite bundle map
\[
    \tilde{\phi}_{\nabla}\colon\phi^{*}A_{\cG}^{*}\oplus(\ker(d\phi))^{*}\xra{(\zeta^{-1})^{*}}A_{\cG}[N]^{*}\xra{\phi_{\nabla}}A_{\cG}^{*}.
\]
A straightforward verification shows that the map
\[
    \phi_{\nabla}|_{x}\colon A_{\cG}[N]^{*}|_{x}\cong(A_{\cG}^{*}|_{\phi(x)}\times T_{x}^{*}N)/\im(\rho_{\cG}^{*}|_{\phi(x)},-(d\phi)_{x}^{*})\to A_{\cG}^{*}|_{\phi(x)}
\]
has the explicit expression
\[
    \phi_{\nabla}|_{x}([(\eta,\alpha)])=\eta+\rho_{\cG}^{*}|_{\phi(x)}(\nabla_{x}^{*}(\alpha)),\quad\forall(\eta,\alpha)\in A_{\cG}^{*}|_{\phi(x)}\times T_{x}^{*}N.
\]
This further implies that $\tilde{\phi}_{\nabla}$ is given by the projection onto the first factor:
\[
    \tilde{\phi}_{\nabla}|_{x}\colon A_{\cG}^{*}|_{\phi(x)}\oplus(\ker(d\phi)_{x})^{*}\to A_{\cG}^{*}|_{\phi(x)},(\eta,\alpha)\mapsto\eta,\quad\forall x\in N.
\]
With these observations, we obtain
\begin{align*}
    T^{*}\cG[A_{\cG}[N]^{*}]&=A_{\cG}[N]^{*}\times_{A_{\cG}^{*}}T^{*}\cG\times_{A_{\cG}^{*}}A_{\cG}[N]^{*}\\
    &\cong\IP{\phi^{*}A_{\cG}^{*}\oplus(\ker(d\phi))^{*}}\times_{A_{\cG}^{*}}T^{*}\cG\times_{A_{\cG}^{*}}\IP{\phi^{*}A_{\cG}^{*}\oplus(\ker(d\phi))^{*}}\\
    &\cong((\ker(d\phi))^{*}\times T^{*}\cG\times(\ker(d\phi))^{*})|_{\cG[N]}.
\end{align*}
Then, we define a bundle isomorphism
\[
    W\colon((\ker(d\phi))^{*}\times T^{*}\cG\times(\ker(d\phi))^{*})|_{\cG[N]}\to A_{\cG}[N]^{*}\times_{A_{\cG}^{*}}T^{*}\cG\times_{A_{\cG}^{*}}A_{\cG}[N]^{*}
\]
by mapping elements via
\begin{align*}
    (\alpha,\beta,\alpha')\mapsto\IP{[(t_{T^{*}\cG}(\beta)-\rho_{\cG}^{*}|_{\phi(x)}(\nabla_{x}^{*}(\tilde{\alpha})),\tilde{\alpha})],\beta,[(s_{T^{*}\cG}(\beta)+\rho_{\cG}^{*}|_{\phi(x')}(\nabla_{x'}^{*}(\tilde{\alpha}')),-\tilde{\alpha}')]}
\end{align*}
for all $(x,g,x')\in\cG[N]$ and all $(\alpha,\beta,\alpha')\in(\ker(d\phi)_{x})^{*}\times T_{g}^{*}\cG\times(\ker(d\phi)_{x'})^{*}$, where $\tilde{\alpha}\in T_{x}^{*}N$ and $\tilde{\alpha}'\in T_{x'}^{*}N$ are any extensions of $\alpha$ and $\alpha'$ respectively. Note that $W$ is obtained by composing the previously established bundle isomorphism
\[
    T^{*}\cG[A_{\cG}[N]^{*}]\cong((\ker(d\phi))^{*}\times T^{*}\cG\times(\ker(d\phi))^{*})|_{\cG[N]}
\]
with the bundle isomorphism
\begin{align*}
    ((\ker(d\phi))^{*}\times T^{*}\cG\times(\ker(d\phi))^{*})|_{\cG[N]}&\xra{\cong}((\ker(d\phi))^{*}\times T^{*}\cG\times(\ker(d\phi))^{*})|_{\cG[N]}.\\
    (\alpha,\beta,\alpha')&\mapsto(\alpha,\beta,-\alpha')
\end{align*}
The composition $W\circ Z^{*}$ yields the bundle isomorphism
\begin{align*}
    W\circ Z^{*}\colon T^{*}\cG[N]&\xra{\cong}((\ker(d\phi))^{*}\times T^{*}\cG\times(\ker(d\phi))^{*})|_{\cG[N]}\\
    &\xra{\cong}A_{\cG}[N]^{*}\times_{A_{\cG}^{*}}T^{*}\cG\times_{A_{\cG}^{*}}A_{\cG}[N]^{*}=T^{*}\cG[A_{\cG}[N]^{*}].
\end{align*}
Furthermore, $W\circ Z^{*}$ is, in fact, a Lie groupoid isomorphism. Indeed, a straightforward verification shows that it admits the explicit expression
\[
    W\circ Z^{*}=\IP{t_{T^{*}\cG[N]},\Phi_{\nabla},s_{T^{*}\cG[N]}}.
\]
Since the constituent maps
\begin{align*}
    (\Phi_{\nabla},\phi_{\nabla})&\colon(T^{*}\cG[N]\rras A_{\cG}[N]^{*})\to(T^{*}\cG\rras A_{\cG}^{*}),\\
    (t_{T^{*}\cG[N]},s_{T^{*}\cG[N]})&\colon(T^{*}\cG[N]\rras A_{\cG}[N]^{*})\to(\Pair(A_{\cG}[N]^{*})\rras A_{\cG}[N]^{*})
\end{align*}
are both Lie groupoid morphisms, it follows immediately that $W\circ Z^{*}$ preserves the Lie groupoid structure.

Since $\tilde{\phi}_{\nabla}$ is given by the projection and $\phi$ is a surjective smooth submersion, it follows that $\phi_{\nabla}$ is also a surjective smooth submersion. Therefore, $(\Phi_{\nabla},\phi_{\nabla})$ is a Morita morphism of Lie groupoids.
\end{proof}

The explicit bundle isomorphisms established in the preceding proof will play a crucial role in our subsequent constructions. It is a well-known fact that quasi-Poisson structures can be characterized as Maurer-Cartan elements in canonical graded Lie $2$-algebras (see \cite[Proposition~3.2]{BCLX22}). Consequently, transferring a quasi-Poisson structure is equivalent to transferring the corresponding Maurer-Cartan element.

This perspective naturally guides us to construct appropriate morphisms between graded Lie $2$-algebras. In what follows, we will explicitly construct a set of linear maps
\begin{align*}
    I_{\nabla}&\colon\Sigma^{\bullet}(A_{\cG})\to\Sigma^{\bullet}(A_{\cG}[N]),\\
    J_{\nabla}&\colon\cT_{\mult}^{\bullet}\cG\to\cT_{\mult}^{\bullet}\cG[N],\\
    I_{0}&\colon\Sigma^{\bullet}(A_{\cG}[N])\to\Sigma^{\bullet}(A_{\cG}),\\
    I_{1}&\colon\cT_{\mult}^{\bullet}\cG[N]\to\cT_{\mult}^{\bullet}\cG,\\
    H_{\nabla}&\colon\cT_{\mult}^{\bullet}\cG[N]\to\Sigma^{\bullet}(A_{\cG}[N])
\end{align*}
satisfying the following properties:
\begin{enumerate}[label={\upshape(\alph*)}, leftmargin=*]
    \item $(I_{0},I_{1})$ and $(I_{\nabla},J_{\nabla})$ are chain maps between the chain complexes
    \[
        \Sigma^{\bullet}(A_{\cG}[N])\xra{d_{\cG[N]}}\cT_{\mult}^{\bullet}\cG[N]\quad\text{and}\quad\Sigma^{\bullet}(A_{\cG})\xra{d_{\cG}}\cT_{\mult}^{\bullet}\cG;
    \]
    \item the composition $(I_{0},I_{1})\circ(I_{\nabla},J_{\nabla})$ of chain maps is equal to the identity;
    \item the composition $(I_{\nabla},J_{\nabla})\circ(I_{0},I_{1})$ is chain homotopic to the identity via the chain homotopy $H_{\nabla}$.
\end{enumerate}
We summarize these maps and their homotopy relations in the following diagram:
\begin{equation*}
    \begin{tikzcd}
        \Sigma^{\bullet}(A_{\cG}) & \Sigma^{\bullet}(A_{\cG}[N]) \\
        \cT_{\mult}^{\bullet}\cG & \cT_{\mult}^{\bullet}\cG[N].
        \arrow["I_{\nabla}", shift left, from=1-1, to=1-2] \arrow["d_{\cG}"', from=1-1, to=2-1] \arrow["I_{0}", shift left, from=1-2, to=1-1] \arrow["d_{\cG[N]}"', from=1-2, to=2-2] \arrow["J_{\nabla}"', shift right, from=2-1, to=2-2] \arrow["H_{\nabla}"', shift right=2, curve={height=6pt}, from=2-2, to=1-2] \arrow["I_{1}"', shift right, from=2-2, to=2-1]
    \end{tikzcd}
\end{equation*}
We now proceed with the explicit constructions of these maps. Fix $k\geq -1$ and choose arbitrary elements
\[
    a\in\Sigma^{k}(A_{\cG}[N]),b\in\Sigma^{k}(A_{\cG}),X\in\cT_{\mult}^{k}\cG[N],\quad\text{and}\quad Y\in\cT_{\mult}^{k}\cG.
\]
We define the maps $I_{\nabla}$ and $J_{\nabla}$ pointwise by
\begin{align*}
    I_{\nabla}(b)|_{x}&=(i_{\nabla}|_{x})_{*}(b|_{\phi(x)}),\quad\forall x\in N,\\
    J_{\nabla}(Y)|_{(x,g,x')}&=(j_{\nabla}|_{(x,g,x')})_{*}(Y|_{g}),\quad\forall(x,g,x')\in\cG[N].
\end{align*}
These constructions satisfy the following properties:

\begin{Lemma}\label{Lemma:ChainMap1}
$\{I_{\nabla}(b)|_{x}\}_{x\in N}$ and $\{J_{\nabla}(Y)|_{(x,g,x')}\}_{(x,g,x')\in\cG[N]}$ yield $I_{\nabla}(b)\in\Sigma^{k}(A_{\cG}[N])$ and $J_{\nabla}(Y)\in\cT_{\mult}^{k}\cG[N]$, respectively. Furthermore, the pair $(I_{\nabla},J_{\nabla})$ constitutes a chain map, i.e., $J_{\nabla}\circ d_{\cG}=d_{\cG[N]}\circ I_{\nabla}$.
\end{Lemma}

\begin{proof}
That $J_{\nabla}(Y)$ is a multiplicative multivector field follows from the facts that $(\Phi_{\nabla},\phi_{\nabla})$ is a Lie groupoid morphism and that $\Phi_{\nabla}$ is the dual of $j_{\nabla}$. The remaining parts follow from a straightforward verification.
\end{proof}

To construct the pair $(I_{0},I_{1})$, we make use of the surjective smooth submersion $\phi$. We fix an open covering $\{U_{i}\}_{i\in I}$ of $M$ such that for each $i\in I$, there exists a smooth local section $\sigma_{i}\colon U_{i}\to N$ with $\phi\circ\sigma_{i}=\id_{U_{i}}$. For any $i_{1},i_{2}\in I$, we denote $\cG[U_{i_{2}},U_{i_{1}}]=s_{\cG}^{-1}(U_{i_{1}})\cap t_{\cG}^{-1}(U_{i_{2}})$ and define the map
\[
    \hat{\sigma}_{i_{1},i_{2}}\colon\cG[U_{i_{2}},U_{i_{1}}]\to\cG[N],\quad g\mapsto(\sigma_{i_{2}}(t_{\cG}(g)),g,\sigma_{i_{1}}(s_{\cG}(g))).
\]
We also fix any partition of unity $\{\chi_{i}\}_{i\in I}$ subordinate to $\{U_{i}\}_{i\in I}$ and consider
\begin{align*}
    \tilde{X}|_{(x,g,x')}&=\sum_{i_{1},i_{2}\in I}\chi_{i_{1}}(s_{\cG}(g))\chi_{i_{2}}(t_{\cG}(g))(j_{\nabla}|_{(x,g,x')})_{*}(((d\Phi)_{\hat{\sigma}_{i_{1},i_{2}}(g)})_{*}(X|_{\hat{\sigma}_{i_{1},i_{2}}(g)})),\\
    I_{1}(X)|_{g}&=\sum_{i_{1},i_{2}\in I}\chi_{i_{1}}(s_{\cG}(g))\chi_{i_{2}}(t_{\cG}(g))((d\Phi)_{\hat{\sigma}_{i_{1},i_{2}}(g)})_{*}(X|_{\hat{\sigma}_{i_{1},i_{2}}(g)})
\end{align*}
for all $(x,g,x')\in\cG[N]$ and all $g\in\cG$. A direct verification yields the following result:

\begin{Lemma}
 $\{\tilde{X}|_{(x,g,x')}\}_{(x,g,x')\in\cG[N]}$ and $\{I_{1}(X)|_{g}\}_{g\in\cG}$ yield $\tilde{X}\in\cT_{\mult}^{k}\cG[N]$ and $I_{1}(X)\in\cT_{\mult}^{k}\cG$, respectively. Moreover, $I_{1}(X)$ and $\tilde{X}$ are $\Phi$-related.
\end{Lemma}

Similarly, we consider
\begin{align*}
    \tilde{a}|_{x}&=\sum_{i\in I}\chi_{i}(\phi(x))(i_{\nabla}|_{x})_{*}((\tilde{\phi}|_{\sigma_{i}(\phi(x))})_{*}(a|_{\sigma_{i}(\phi(x))})),\\
    I_{0}(a)|_{y}&=\sum_{i\in I}\chi_{i}(y)(\tilde{\phi}|_{\sigma_{i}(y)})_{*}(a|_{\sigma_{i}(y)})
\end{align*}
for all $x\in N$ and all $y\in M$. One can directly check the following properties:

\begin{Lemma}\label{Lemma:ChainMap2}
    \begin{enumerate}[label=(\alph*), leftmargin=*]
        \item The collections $\{\tilde{a}|_{x}\}_{x\in N}$ and $\{I_{0}(a)|_{y}\}_{y\in M}$ yield $\tilde{a}\in\Sigma^{k}(A_{\cG}[N])$ and $I_{0}(a)\in\Sigma^{k}(A_{\cG})$, respectively. Moreover, $I_{0}(a)$ and $\tilde{a}$ are $\tilde{\phi}$-related.
        \item The pair $(I_{0},I_{1})$ constitutes a chain map, i.e., $d_{\cG}\circ I_{0}=I_{1}\circ d_{\cG[N]}$. Moreover, $I_{0}\circ I_{\nabla}=\id_{\Sigma^{\bullet}(A_{\cG})}$ and $I_{1}\circ J_{\nabla}=\id_{\cT_{\mult}^{\bullet}\cG}$.
    \end{enumerate}
\end{Lemma}

Now, we construct the chain homotopy $H_{\nabla}$. For each $i\in I$ and any $y\in U_{i}$, we define the map
\begin{align*}
    \hat{\sigma}_{i}|_{y}\colon A_{\cG}^{*}|_{y}&\to A_{\cG}[N]^{*}|_{\sigma_{i}(y)}\cong(A_{\cG}^{*}|_{y}\times T_{\sigma_{i}(y)}^{*}N)/\im(\rho_{\cG}^{*}|_{y},-(d\phi)_{\sigma_{i}(y)}^{*}),\\
    \eta&\mapsto[(\eta,0)].
\end{align*}
It is straightforward to check the following property:

\begin{Lemma}
For each $i\in I$, the collection $\{\hat{\sigma}_{i}|_{y}\}_{y\in U_{i}}$ constitutes a bundle map $\hat{\sigma}_{i}\colon A_{\cG}^{*}|_{U_{i}}\to A_{\cG}[N]^{*}|_{\phi^{-1}(U_{i})}$ over $\sigma_{i}$ satisfying $\phi_{\nabla}|_{\phi^{-1}(U_{i})}\circ\hat{\sigma}_{i}=\id_{A_{\cG}^{*}|_{U_{i}}}$.
\end{Lemma}

Then, for each $i\in I$, we introduce the maps
\begin{align*}
    \tau_{i}\colon\phi^{-1}(U_{i})&\to\cG[N],x\mapsto\IP{x,1_{\phi(x)},\sigma_{i}(\phi(x))},\\
    \hat{\tau}_{i,0}|_{x}\colon A_{\cG}[N]^{*}|_{x}&\to A_{\cG}[N]^{*}|_{x}\times_{A_{\cG}^{*}|_{\phi(x)}}T_{1_{\phi(x)}}^{*}\cG\times_{A_{\cG}^{*}|_{\phi(x)}}A_{\cG}[N]^{*}|_{\sigma_{i}(\phi(x))},\\
    \xi&\mapsto\IP{\xi,\epsilon_{T^{*}\cG}|_{\phi(x)}(\phi_{\nabla}|_{x}(\xi)),\hat{\sigma}_{i}|_{\phi(x)}(\phi_{\nabla}|_{x}(\xi))},
\end{align*}
and consider the composition
\begin{align*}
    \hat{\tau}_{i}|_{x}\colon A_{\cG}[N]^{*}|_{x}&\xra{\hat{\tau}_{i,0}|_{x}}A_{\cG}[N]^{*}|_{x}\times_{A_{\cG}^{*}|_{\phi(x)}}T_{1_{\phi(x)}}^{*}\cG\times_{A_{\cG}^{*}|_{\phi(x)}}A_{\cG}[N]^{*}|_{\sigma_{i}(\phi(x))}\\
    &\xra{(W_{\tau_{i}(x)}\circ Z_{\tau_{i}(x)}^{*})^{-1}}T_{\tau_{i}(x)}^{*}\cG[N],\quad\forall x\in\phi^{-1}(U_{i}).
\end{align*}
We can easily verify that:

\begin{Lemma}
For each $i\in I$, the collection $\{\hat{\tau}_{i}|_{x}\}_{x\in\phi^{-1}(U_{i})}$ constitutes a bundle map $\hat{\tau}_{i}\colon A_{\cG}[N]^{*}|_{\phi^{-1}(U_{i})}\to T^{*}\cG[N]$ over $\tau_{i}$.
\end{Lemma}

Note that for each $i\in I$ and each $x\in\phi^{-1}(U_{i})$, the dual map $(\hat{\tau}_{i}|_{x})^{*}\colon T_{\tau_{i}(x)}\cG[N]\to A_{\cG}[N]|_{x}$ will play a critical role in defining $H_{\nabla}$. By analyzing $(\hat{\tau}_{i}|_{x})^{*}$ in a similar way as in the proof of Proposition~\ref{Prop:VBMoritaMap}, we obtain:
\begin{Lemma}
For each $i\in I$ and each $x\in\phi^{-1}(U_{i})$, the dual map $(\hat{\tau}_{i}|_{x})^{*}$ has the expression
\[
    (\hat{\tau}_{i}|_{x})^{*}=(\pr_{A_{\cG}}|_{\phi(x)}\circ(d\Phi)_{\tau_{i}(x)},(dt_{\cG[N]})_{\tau_{i}(x)}-\nabla_{x}\circ(d\phi)_{\sigma_{i}(\phi(x))}\circ(ds_{\cG[N]})_{\tau_{i}(x)}),
\]
or in other words,
\[
    (\hat{\tau}_{i}|_{x})^{*}(v,u,v')=(\pr_{A_{\cG}}|_{\phi(x)}(u),v-\nabla_{x}((d\phi)_{\sigma_{i}(\phi(x))}(v'))),\quad\forall(v,u,v')\in T_{\tau_{i}(x)}\cG[N].
\]
\end{Lemma}

We use the above constructions to define $H_{\nabla}$. For any $x\in N$, we define
\begin{align*}
    H_{\nabla}(X)|_{x}&=\sum_{i\in I}\chi_{i}(\phi(x))((\hat{\tau}_{i}|_{x})^{*})_{*}(X|_{\tau_{i}(x)})\\
    &=\sum_{i\in I}\chi_{i}(\phi(x))\big(\pr_{A_{\cG}}|_{\phi(x)}\circ(d\Phi)_{\tau_{i}(x)},\\
    &\qquad\qquad(dt_{\cG[N]})_{\tau_{i}(x)}-\nabla_{x}\circ(d\phi)_{\sigma_{i}(\phi(x))}\circ(ds_{\cG[N]})_{\tau_{i}(x)}\big)_{*}(X|_{\tau_{i}(x)}).
\end{align*}
We have the following properties:

\begin{Lemma}\label{Lemma:ChainHomotopy}
    \begin{enumerate}[label=(\alph*), leftmargin=*]
        \item The collection $\{H_{\nabla}(X)|_{x}\}_{x\in N}$ yields $H_{\nabla}(X)\in\Sigma^{k}(A_{\cG}[N])$.
        \item Let $\Sigma^{\bullet}(A_{\cG}[N])_{\Proj}$ denote the collection of projectable multisections in $\Sigma^{\bullet}(A_{\cG}[N])$, i.e., those that are $\tilde{\phi}$-related to multisections in $\Sigma^{\bullet}(A_{\cG})$. Similarly, let $\cT_{\mult}^{\bullet}\cG[N]_{\Proj}$ denote the collection of projectable multivector fields, i.e., those that are $\Phi$-related to multivector fields in $\cT_{\mult}^{\bullet}\cG$. Then, the map $H_{\nabla}\colon\cT_{\mult}^{\bullet}\cG[N]\to\Sigma^{\bullet}(A_{\cG}[N])$ restricts to a map $\cT_{\mult}^{\bullet}\cG[N]_{\Proj}\to\Sigma^{\bullet}(A_{\cG}[N])_{\Proj}$.
        \item For any $Y\in\cT_{\mult}^{\bullet}(\cG)$ and any $b\in\Sigma^{\bullet}(A_{\cG})$, the elements $I_{\nabla}(b)$ and $J_{\nabla}(Y)$ are projectable. Moreover, for any $X\in\cT_{\mult}^{\bullet}(\cG[N])_{\Proj}$, the multisection $H_{\nabla}(X)$ is $\tilde{\phi}$-related to $0$.
        \item The map $H_{\nabla}$ is a chain homotopy between the identity and the composition $(I_{\nabla},J_{\nabla})\circ(I_{0},I_{1})$. Explicitly, we have the equalities
        \[
            \id_{\Sigma^{\bullet}(A_{\cG}[N])}-I_{\nabla}\circ I_{0}=H_{\nabla}\circ d_{\cG[N]}\quad\text{and}\quad\id_{\cT_{\mult}^{\bullet}\cG[N]}-J_{\nabla}\circ I_{1}=d_{\cG[N]}\circ H_{\nabla}.
        \]
    \end{enumerate}
\end{Lemma}

\begin{proof}
We only prove the equality
\[
    \id_{\cT_{\mult}^{\bullet}\cG[N]}-J_{\nabla}\circ I_{1}=d_{\cG[N]}\circ H_{\nabla},
\]
and the remaining assertions follow from straightforward verifications. Fix any $(x,g,x')\in\cG[N]$ and any $\mu_{1},\cdots,\mu_{k+1}\in T_{(x,g,x')}^{*}\cG[N]$. We need to show that
\begin{align*}
    \MoveEqLeft X|_{(x,g,x')}(\mu_{1},\dots,\mu_{k+1})+H_{\nabla}(X)^{l}|_{(x,g,x')}(\mu_{1},\dots,\mu_{k+1}) \\
    &=H_{\nabla}(X)^{r}|_{(x,g,x')}(\mu_{1},\dots,\mu_{k+1})+J_{\nabla}(I_{1}(X))|_{(x,g,x')}(\mu_{1},\dots,\mu_{k+1}).
\end{align*}
For any $i_{1},i_{2}\in I$, we set
\[
    \delta_{i_{1},i_{2},(x,g,x')}=\IP{\nabla_{x}\circ(dt_{\cG})_{g}\circ(d\Phi)_{\hat{\sigma}_{i_{1},i_{2}}(g)},(d\Phi)_{\hat{\sigma}_{i_{1},i_{2}}(g)},\nabla_{x'}\circ(ds_{\cG})_{g}\circ(d\Phi)_{\hat{\sigma}_{i_{1},i_{2}}(g)}}
\]
and we also introduce the following two auxiliary maps:
\begin{align*}
    \delta_{\tau_{i_{1}}(x')}^{L}&\colon T_{\tau_{i_{1}}(x')}\cG[N]\to T_{1_{x'}}\cG[N],\quad(v,u,v')\mapsto\IP{v,u,(\nabla_{x'}\circ(d\phi)_{\sigma_{i_{1}}(\phi(x'))})(v')},\\
    \delta_{\tau_{i_{2}}(x)}^{R}&\colon T_{\tau_{i_{2}}(x)}\cG[N]\to T_{1_{x}}\cG[N],\quad(v,u,v')\mapsto\IP{v,u,(\nabla_{x}\circ(d\phi)_{\sigma_{i_{2}}(\phi(x))})(v')}.
\end{align*}
A direct computation shows that
\begin{align*}
    \MoveEqLeft J_{\nabla}(I_{1}(X))|_{(x,g,x')}(\mu_{1},\dots,\mu_{k+1})\\
    &=\sum_{i_{1},i_{2}\in I}\chi_{i_{1}}(\phi(x'))\chi_{i_{2}}(\phi(x))X|_{\hat{\sigma}_{i_{1},i_{2}}(g)}\IP{\delta_{i_{1},i_{2},(x,g,x')}^{*}(\mu_{1}),\dots,\delta_{i_{1},i_{2},(x,g,x')}^{*}(\mu_{k+1})},
\end{align*}
and for the right and left translations of $H_\nabla(X)$, we have
\begin{align*}
    \MoveEqLeft H_{\nabla}(X)^{r}|_{(x,g,x')}=\sum_{i_{1},i_{2}\in I}\chi_{i_{1}}(\phi(x'))\chi_{i_{2}}(\phi(x))\\
    &\times X|_{\tau_{i_{2}}(x)}
    \begin{aligned}[t]
        \Big(&\IP{(\delta_{\tau_{i_{2}}(x)}^{R})^{*}\circ\epsilon_{T^{*}\cG[N]}|_{x}\circ t_{T^{*}\cG[N]}|_{(x,g,x')}}(\mu_{1}),\dots,\\
        &\IP{(\delta_{\tau_{i_{2}}(x)}^{R})^{*}\circ\epsilon_{T^{*}\cG[N]}|_{x}\circ t_{T^{*}\cG[N]}|_{(x,g,x')}}(\mu_{k+1})\Big),
    \end{aligned} \\
    \MoveEqLeft H_{\nabla}(X)^{l}|_{(x,g,x')}=\sum_{i_{1},i_{2}\in I}\chi_{i_{1}}(\phi(x'))\chi_{i_{2}}(\phi(x))\\
    &\times X|_{\tau_{i_{1}}(x')}
    \begin{aligned}[t]
        \Big(&\IP{(\delta_{\tau_{i_{1}}(x')}^{L})^{*}\circ\epsilon_{T^{*}\cG[N]}|_{x'}\circ s_{T^{*}\cG[N]}|_{(x,g,x')}}(\mu_{1}),\dots,\\
        &\IP{(\delta_{\tau_{i_{1}}(x')}^{L})^{*}\circ\epsilon_{T^{*}\cG[N]}|_{x'}\circ s_{T^{*}\cG[N]}|_{(x,g,x')}}(\mu_{k+1})\Big).
    \end{aligned}
\end{align*}
Note that for all $i_{1},i_{2}\in I$, we have
\[
    p\defeq(x,g,\sigma_{i_{1}}(\phi(x')))=\tau_{i_{2}}(x)\cdot\hat{\sigma}_{i_{1},i_{2}}(g)=(x,g,x')\cdot\tau_{i_{1}}(x').
\]
We claim that for any $1\leq i\leq k+1$ and any $i_{1},i_{2}\in I$, the following holds:
\begin{align}
    \begin{aligned}[t]\label{Eq:ProductIdentity}
        \MoveEqLeft \IP{(\delta_{\tau_{i_{2}}(x)}^{R})^{*}\circ\epsilon_{T^{*}\cG[N]}|_{x}\circ t_{T^{*}\cG[N]}|_{(x,g,x')}}(\mu_{i})\cdot\delta_{i_{1},i_{2},(x,g,x')}^{*}(\mu_{i})\\
        &=\mu_{i}\cdot\IP{(\delta_{\tau_{i_{1}}(x')}^{L})^{*}\circ\epsilon_{T^{*}\cG[N]}|_{x'}\circ s_{T^{*}\cG[N]}|_{(x,g,x')}}(\mu_{i}).
    \end{aligned}
\end{align}
Assuming this claim holds, the multiplicativity of $X$ immediately yields the desired chain homotopy identity.

Straightforward but lengthy computation verifies that both products in \eqref{Eq:ProductIdentity} are well-defined. To see that these two products coincide, it is useful to specify a way of decomposing elements in $T_{p}\cG[N]$ into products of two elements in different tangent spaces. Consider the tangent groupoid $(T\cG\rras TM)\to(\cG\rras M)$ and choose a cleavage
\[
    \sigma_{\cG}\colon s_{\cG}^{*}TM\to T\cG
\]
for the tangent groupoid, i.e., a linear splitting of the exact sequence
\[
    0\to t_{\cG}^{*}A_{\cG}\xra{R_{\cdot}^{\cG}}T\cG\xra{ds_{\cG}}s_{\cG}^{*}TM\to0
\]
which is unital, i.e., $\sigma_{\cG}(v)=1_{v}$ for all $x\in M$ and all $v\in T_{x}M$. The existence of such a cleavage follows from a standard partition of unity argument. $\sigma_{\cG}$ naturally induces a linear splitting
\[
    \sigma_{\cG[N]}\colon s_{\cG[N]}^{*}TN\to T\cG[N]
\]
for the tangent groupoid $(T\cG[N]\rras TN)\to(\cG[N]\rras N)$, which is explicitly given by
\begin{align*}
    \sigma_{\cG[N]}|_{(x,g,x')}&=\IP{\nabla_{x}\circ(dt_{\cG})_{g}\circ\sigma_{\cG}|_{g}\circ(d\phi)_{x'},\sigma_{\cG}|_{g}\circ(d\phi)_{x'},\id_{T_{x'}N}}\\
    &\colon T_{x'}N\to T_{(x,g,x')}\cG[N]=T_{x}N\times_{T_{\phi(x)}M}T_{g}\cG\times_{T_{\phi(x')}M}T_{x'}N.
\end{align*}
Using this splitting, we can decompose any element $u\in T_{p}\cG[N]$ into the following products:
\begin{align*}
    u&=u\cdot\IP{\IP{\sigma_{\cG[N]}|_{\hat{\sigma}_{i_{1},i_{2}}(g)}\circ(ds_{\cG[N]})_{p}}(u)}^{-1}\cdot\IP{\sigma_{\cG[N]}|_{\hat{\sigma}_{i_{1},i_{2}}(g)}\circ(ds_{\cG[N]})_{p}}(u),\\
    u&=u\cdot\IP{\IP{\sigma_{\cG[N]}|_{\tau_{i_{1}}(x')}\circ(ds_{\cG[N]})_{p}}(u)}^{-1}\cdot\IP{\sigma_{\cG[N]}|_{\tau_{i_{1}}(x')}\circ(ds_{\cG[N]})_{p}}(u).
\end{align*}
We consider the action of both products in (\ref{Eq:ProductIdentity}) on any $u\in T_{p}\cG[N]$. Combining these decompositions with the unitality of $\sigma_{\cG}$, we obtain that these two actions coincide. Therefore, we obtain (\ref{Eq:ProductIdentity}). This completes the proof.
\end{proof}

So far, we have constructed chain homotopy equivalences between the chain complexes
\[
    \Sigma^{\bullet}(A_{\cG}[N])\xra{d_{\cG[N]}}\cT_{\mult}^{\bullet}\cG[N]\quad\text{and}\quad\Sigma^{\bullet}(A_{\cG})\xra{d_{\cG}}\cT_{\mult}^{\bullet}\cG.
\]
We extend these to homotopy equivalences of graded Lie $2$-algebras, which will in turn allow us to transfer Maurer-Cartan elements (and equivalently, quasi-Poisson structures) from one space to the other. Such an extension is considerably more tractable if we can establish that at least one of the chain maps is, in fact, a strict morphism of graded Lie $2$-algebras (i.e., with a vanishing quadratic term). We achieve this by considering the following diagram:
\begin{equation*}
    \begin{tikzcd}
        \Sigma^{\bullet}(A_{\cG}) &&& \Sigma^{\bullet}(A_{\cG}[N])_{\Proj} && \Sigma^{\bullet}(A_{\cG}[N]) \\
        \\
        \cT_{\mult}^{\bullet}\cG &&& \cT_{\mult}^{\bullet}\cG[N]_{\Proj} && \cT_{\mult}^{\bullet}\cG[N].
        \arrow["{{{I_{\nabla}}}}", shift left, from=1-1, to=1-4] \arrow["{{{d_{\cG}}}}"', from=1-1, to=3-1] \arrow["{{{\pr_{0}=I_{0}|_{\Sigma^{\bullet}(A_{\cG}[N])_{\Proj}}}}}", shift left, from=1-4, to=1-1] \arrow["{{i_{0}}}", shift left, hook, from=1-4, to=1-6] \arrow["{{{d_{\cG[N]}'=d_{\cG[N]}|_{\Sigma^{\bullet}(A_{\cG}[N])_{\Proj}}}}}"', from=1-4, to=3-4] \arrow["{{I_{\nabla}\circ I_{0}}}", shift left, from=1-6, to=1-4] \arrow["{{{d_{\cG[N]}}}}"', from=1-6, to=3-6] \arrow["{{{J_{\nabla}}}}", shift left, from=3-1, to=3-4] \arrow["{H_{\nabla}'=H_{\nabla}|_{\cT_{\mult}^{\bullet}\cG[N]_{\Proj}}}"', shift right=2, curve={height=6pt}, from=3-4, to=1-4] \arrow["{{{\pr_{1}=I_{1}|_{\cT_{\mult}^{\bullet}\cG[N]_{\Proj}}}}}", shift left, from=3-4, to=3-1] \arrow["{{i_{1}}}", shift left, hook, from=3-4, to=3-6] \arrow["H_{\nabla}"', shift right=2, curve={height=6pt}, from=3-6, to=1-6] \arrow["{{J_{\nabla}\circ I_{1}}}", shift left, from=3-6, to=3-4]
    \end{tikzcd}
\end{equation*}
Here, $i_{0}$ and $i_{1}$ are the natural inclusions. Note that $\pr_{0}$ and $\pr_{1}$ are the natural projections by the definition of $I_{0}$ and $I_{1}$ (recalling that the canonical Lie algebroid morphism $A_{\cG}[N]\to A_{\cG}$ and Lie groupoid morphism $\cG[N]\to\cG$ are given by projections). Since both $(I_{\nabla},J_{\nabla})$ and $(I_{0},I_{1})$ are chain maps satisfying the chain homotopy identities
\[
    \id_{\Sigma^{\bullet}(A_{\cG}[N])}-I_{\nabla}\circ I_{0}=H_{\nabla}\circ d_{\cG[N]}\quad\text{and}\quad\id_{\cT_{\mult}^{\bullet}\cG[N]}-J_{\nabla}\circ I_{1}=d_{\cG[N]}\circ H_{\nabla},
\]
we immediately deduce the following properties:

\begin{Lemma}
    \begin{enumerate}[label=(\alph*), leftmargin=*]
        \item The pairs $(I_{\nabla},J_{\nabla})$, $(\pr_{0},\pr_{1})$, $(I_{\nabla}\circ I_{0},J_{\nabla}\circ I_{1})$, and $(i_{0},i_{1})$ are all chain maps. Explicitly, we have
        \begin{align*}
            d_{\cG[N]}'\circ I_{\nabla}&=J_{\nabla}\circ d_{\cG},&\pr_{1}\circ d_{\cG[N]}'&=d_{\cG}\circ\pr_{0},\\
            d_{\cG[N]}\circ i_{0}&=i_{1}\circ d_{\cG[N]}',&d_{\cG[N]}'\circ I_{\nabla}\circ I_{0}&=J_{\nabla}\circ I_{1}\circ d_{\cG[N]}.
        \end{align*}
        \item The chain maps $(I_{\nabla},J_{\nabla})$ and $(\pr_{0},\pr_{1})$ are homotopy inverses to each other, with chain homotopies given by $0$ and $H_{\nabla}'$. That is,
        \begin{align*}
            \pr_{0}\circ I_{\nabla}&=\id_{\Sigma^{\bullet}(A_{\cG})},&\pr_{1}\circ J_{\nabla}&=\id_{\cT_{\mult}^{\bullet}\cG},\\
            H_{\nabla}'\circ d_{\cG[N]}'&=\id_{\Sigma^{\bullet}(A_{\cG}[N])_{\Proj}}-I_{\nabla}\circ\pr_{0},&d_{\cG[N]}'\circ H_{\nabla}'&=\id_{\cT_{\mult}^{\bullet}\cG[N]_{\Proj}}-J_{\nabla}\circ\pr_{1}.
        \end{align*}
        Furthermore, the chain maps $(I_{\nabla}\circ I_{0},J_{\nabla}\circ I_{1})$, and $(i_{0},i_{1})$ are homotopy inverses to each other, with chain homotopies given by $H_{\nabla}'$ and $H_{\nabla}$. That is,
        \begin{align*}
            H_{\nabla}'\circ d_{\cG[N]}'&=\id_{\Sigma^{\bullet}(A_{\cG}[N])_{\Proj}}-I_{\nabla}\circ I_{0}\circ i_{0},\\
            d_{\cG[N]}'\circ H_{\nabla}'&=\id_{\cT_{\mult}^{\bullet}\cG[N]_{\Proj}}-J_{\nabla}\circ I_{1}\circ i_{1},\\
            H_{\nabla}\circ d_{\cG[N]}&=\id_{\Sigma^{\bullet}(A_{\cG}[N])}-i_{0}\circ I_{\nabla}\circ I_{0},\\
            d_{\cG[N]}\circ H_{\nabla}&=\id_{\cT_{\mult}^{\bullet}\cG[N]}-i_{1}\circ J_{\nabla}\circ I_{1}.
        \end{align*}
    \end{enumerate}
\end{Lemma}

Since the property of being projectable is preserved under the differential $d_{\cG[N]}$, the Schouten bracket $\LB{\cdot,\cdot}_{\cG[N]}$, and the action $\delta\colon\cT_{\mult}^{\bullet}\cG[N]\times\Sigma^{\bullet}(A_{\cG}[N])\to\Sigma^{\bullet}(A_{\cG}[N])$, we obtain the following result:

\begin{Lemma}
The pairs $(\pr_{0},\pr_{1})$ and $(i_{0},i_{1})$ define morphisms of graded Lie $2$-algebras with the quadratic terms being zero.
\end{Lemma}

Having established strict morphisms of graded Lie $2$-algebras for the corresponding squares in the preceding diagram, we now explicitly extend the remaining chain maps.

\begin{Lemma}\label{Lemma:MorphismsBetweenGradedLie2AlgebrasAndHomotopy}
    \begin{enumerate}[label=(\alph*), leftmargin=*]
        \item Consider the map
        \[
            g_{1}=I_{\nabla}\oplus J_{\nabla}\colon\Sigma^{\bullet}(A_{\cG})[1]\oplus\cT_{\mult}^{\bullet}\cG\to\Sigma^{\bullet}(A_{\cG}[N])_{\Proj}[1]\oplus\cT_{\mult}^{\bullet}\cG[N]_{\Proj}
        \]
        and the map $g_{2}\colon\cT_{\mult}^{\bullet}\cG\wedge\cT_{\mult}^{\bullet}\cG\to\Sigma^{\bullet}(A_{\cG}[N])_{\Proj}[1]$ given by
        \[
            g_{2}(Y,Y')=H_{\nabla}\IP{\LB{g_{1}(Y),g_{1}(Y')}_{\cG[N]}-g_{1}\IP{\LB{Y,Y'}_{\cG}}}
        \]
        for all $Y,Y'\in\cT_{\mult}^{\bullet}\cG$. Then, the pair $(g_{1},g_{2})$ constitutes a morphism of graded Lie $2$-algebras
        \begin{align*}
            g\colon&\IP{\Sigma^{\bullet}(A_{\cG})[1]\oplus\cT_{\mult}^{\bullet}\cG,d_{\cG},-\LB{\cdot,\cdot}_{\cG},\triangleright_{\cG}}\\
            &\rightsquigarrow\IP{\Sigma^{\bullet}(A_{\cG}[N])_{\Proj}[1]\oplus\cT_{\mult}^{\bullet}\cG[N]_{\Proj},d_{\cG[N]},-\LB{\cdot,\cdot}_{\cG[N]},\triangleright_{\cG[N]}}.
        \end{align*}
        Moreover, let $f$ denote the morphism of graded Lie $2$-algebras induced by $(\pr_{0},\pr_{1})$. Then, $f$ and $g$ are homotopy inverses to each other, with homotopies given by $0$ and $-H_{\nabla}$. Explicitly, alongside the chain homotopy identities, we also have
        \begin{align*}
            (g\circ f)_{2}(X,X')&=g_{2}(f_{1}(X),f_{1}(X'))=g_{2}(\pr_{1}(X),\pr_{1}(X'))\\
            &= 
            \begin{aligned}[t]
                &H_{\nabla}\IP{\LB{X,X'}_{\cG[N]}}+ (-1)^{|X|_{\cT_{\mult}^{\bullet}\cG[N]}|X'|_{\cT_{\mult}^{\bullet}\cG[N]}}\delta_{X'}(H_{\nabla}(X))\\
                &-\delta_{X}(H_{\nabla}(X'))+\LB{H_{\nabla}(X),H_{\nabla}(X')}_{A_{\cG}[N]},
            \end{aligned}\\
            (f\circ g)_{2}(Y,Y')&=f_{1}(g_{2}(Y,Y'))=\pr_{0}(g_{2}(Y,Y'))=0
        \end{align*}
        for any $X,X'\in\cT_{\mult}^{\bullet}\cG[N]_{\Proj}$ and any $Y,Y'\in\cT_{\mult}^{\bullet}\cG$.
        \item Consider the map
        \begin{align*}
            \MoveEqLeft g_{1}=(I_{\nabla}\circ I_{0})\oplus(J_{\nabla}\circ I_{1})\\
            &\colon\Sigma^{\bullet}(A_{\cG}[N])[1]\oplus\cT_{\mult}^{\bullet}\cG[N]\to\Sigma^{\bullet}(A_{\cG}[N])_{\Proj}[1]\oplus\cT_{\mult}^{\bullet}\cG[N]_{\Proj},
        \end{align*}
        and the map $g_{2}\colon\cT_{\mult}^{\bullet}\cG[N]\wedge\cT_{\mult}^{\bullet}\cG[N]\to\Sigma^{\bullet}(A_{\cG}[N])_{\Proj}[1]$ given by
        \begin{align*}
            g_{2}(Z,Z')&=g_{1}\IP{\Theta_{-H_{\nabla}}^{\id}(Z,Z')}+H_{\nabla}\IP{\LB{g_{1}(Z),g_{1}(Z')}_{\cG[N]}}\\
            &\qquad-H_{\nabla}\IP{g_{1}\IP{\LB{Z,Z'}_{\cG[N]}}},\quad\forall Z,Z'\in\cT_{\mult}^{\bullet}\cG[N],
        \end{align*}
        where the term $\Theta_{-H_{\nabla}}^{\id}(Z,Z')$ is explicitly given by
        \begin{align*}
            \Theta_{-H_{\nabla}}^{\id}(Z,Z')&=H_{\nabla}\IP{\LB{Z,Z'}_{\cG[N]}}+(-1)^{|Z|_{\cT_{\mult}^{\bullet}\cG[N]}|Z'|_{\cT_{\mult}^{\bullet}\cG[N]}}\delta_{Z'}(H_{\nabla}(Z))\\
            &\qquad-\delta_{Z}(H_{\nabla}(Z'))+\LB{H_{\nabla}(Z),H_{\nabla}(Z')}_{A_{\cG}[N]}.
        \end{align*}
        Then, the pair $(g_{1},g_{2})$ constitutes a morphism of graded Lie $2$-algebras
        \begin{align*}
        g\colon&\IP{\Sigma^{\bullet}(A_{\cG}[N])[1]\oplus\cT_{\mult}^{\bullet}\cG[N],d_{\cG[N]},-\LB{\cdot,\cdot}_{\cG[N]},\triangleright_{\cG[N]}}\\
        &\rightsquigarrow\IP{\Sigma^{\bullet}(A_{\cG}[N])_{\Proj}[1]\oplus\cT_{\mult}^{\bullet}\cG[N]_{\Proj},d_{\cG[N]},-\LB{\cdot,\cdot}_{\cG[N]},\triangleright_{\cG[N]}}.
        \end{align*}
        Moreover, let $f$ denote the morphism of graded Lie $2$-algebras induced by the inclusions $(i_{0},i_{1})$. Then, $f$ and $g$ are homotopy inverses to each other, with homotopies given by $-H_{\nabla}'$ and $-H_{\nabla}$, respectively. Explicitly, alongside the chain homotopy identities, we also have
        \begin{align*}
            (g\circ f)_{2}(X,X')&=g_{2}(f_{1}(X),f_{1}(X'))=g_{2}(i_{1}(X),i_{1}(X'))\\
            &=
            \begin{aligned}[t]
                &H_{\nabla}\IP{\LB{X,X'}_{\cG[N]}}+ (-1)^{|X|_{\cT_{\mult}^{\bullet}\cG[N]}|X'|_{\cT_{\mult}^{\bullet}\cG[N]}}\delta_{X'}(H_{\nabla}(X))\\
                &-\delta_{X}(H_{\nabla}(X'))+\LB{H_{\nabla}(X),H_{\nabla}(X')}_{A_{\cG}[N]},
            \end{aligned}\\
            (f\circ g)_{2}(Z,Z')&=f_{1}(g_{2}(Z,Z'))=i_{0}(g_{2}(Z,Z'))\\
            &=
            \begin{aligned}[t]
                &H_{\nabla}\IP{\LB{Z,Z'}_{\cG[N]}}+ (-1)^{|Z|_{\cT_{\mult}^{\bullet}\cG[N]}|Z'|_{\cT_{\mult}^{\bullet}\cG[N]}}\delta_{Z'}(H_{\nabla}(Z))\\
                &-\delta_{Z}(H_{\nabla}(Z'))+\LB{H_{\nabla}(Z),H_{\nabla}(Z')}_{A_{\cG}[N]},
            \end{aligned}
        \end{align*}
        for any $X,X'\in\cT_{\mult}^{\bullet}\cG[N]_{\Proj}$ and any $Z,Z'\in\cT_{\mult}^{\bullet}\cG[N]$.
    \end{enumerate}
\end{Lemma}

\begin{proof}
To streamline the exposition, we introduce a unified set of notations for parts (a) and (b). For (a), we set
\begin{align*}
    \fg&=\cT_{\mult}^{\bullet}\cG[N]_{\Proj},\fh=\Sigma^{\bullet}(A_{\cG}[N])_{\Proj}[1],\\
    \fg'&=\cT_{\mult}^{\bullet}\cG,\fh'=\Sigma^{\bullet}(A_{\cG}),h'=0,h=-H',\\
    d&=d_{\cG[N]}',d'=d_{\cG},\LB{\cdot,\cdot}=-\LB{\cdot,\cdot}_{\cG[N]},\LB{\cdot,\cdot}'=-\LB{\cdot,\cdot}_{\cG}.
\end{align*}
For (b), we set
\begin{align*}
    \fg&=\cT_{\mult}^{\bullet}\cG[N]_{\Proj},\fh=\Sigma^{\bullet}(A_{\cG}[N])_{\Proj}[1],\\
    \fg'&=\cT_{\mult}^{\bullet}\cG[N],\fh'=\Sigma^{\bullet}(A_{\cG}[N]),h'=-H,h=-H',\\
    d&=d_{\cG[N]}',d'=d_{\cG[N]},\LB{\cdot,\cdot}=-\LB{\cdot,\cdot}_{\cG[N]},\LB{\cdot,\cdot}'=-\LB{\cdot,\cdot}_{\cG[N]}.
\end{align*}
Furthermore, in both cases (a) and (b), we define
\begin{align*}
    X\triangleright a&=-(-1)^{|X|_{\fg}}\delta_{X}(a),\\
    Y\triangleright'b&=-(-1)^{|Y|_{\fg'}}\delta_{Y}(b),\\
    \Theta_{h}^{\id}(X,X')&=
    \begin{aligned}[t]
        h([X,X'])&+(-1)^{(|X|_{\fg}+1)|X'|_{\fg}}X'\triangleright h(X)\\
        &-(-1)^{|X|_{\fg}}X\triangleright h(X')-(-1)^{|X|_{\fg}}(d(h(X)))\triangleright h(X'),
    \end{aligned}\\
    \Theta_{h'}^{\id}(Y,Y')&=
    \begin{aligned}[t]
        h'([Y,Y']')&+(-1)^{(|Y|_{\fg'}+1)|Y'|_{\fg'}}Y'\triangleright'h'(Y)\\
        &-(-1)^{|Y|_{\fg'}}Y\triangleright'h'(Y')-(-1)^{|Y|_{\fg'}}(d'(h'(Y)))\triangleright'h'(Y')
    \end{aligned}
\end{align*}
for any $X,X'\in\fg$, any $Y,Y'\in\fg'$, any $a\in\fh$, and any $b\in\fh'$. Now, to establish the lemma, we must verify the following five identities for both (a) and (b):
\begin{align}
    &(g\circ f)_{2}(X,Y)=\Theta_{h}^{\id}(X,Y),\label{Eq1}\\
    &(f\circ g)_{2}(X',Y')=\Theta_{h'}^{\id}(X',Y'),\label{Eq2}\\
    &d(g_{2}(X',Y'))=g_{1}([X',Y']')-[g_{1}(X'),g_{1}(Y')]',\label{Eq3}\\
    &(-1)^{|X'|_{\fg'}|a'|_{\fh'}}g_{2}(d'(a'),X')=g_{1}(X')\triangleright g_{1}(a')-g_{1}(X'\triangleright'a'),\label{Eq4}\\
    &\begin{aligned}[t]
    (-1)^{|X'|_{\fg'}(1+|Z'|_{\fg'})}&g_{1}(X')\triangleright g_{2}(Y',Z')\\
    &-(-1)^{|X'|_{\fg'}|Z'|_{\fg'}}g_{2}([X',Y']',Z')+c.p.=0
    \end{aligned}\label{Eq5}
\end{align}
for all $X,Y,Z\in\fg$, any $X',Y',Z'\in\fg'$, and any $a'\in\fh'$. Here, $c.p.$ denotes the cyclic permutations of the arguments $X'$, $Y'$, and $Z'$. Throughout the remainder of the proof, we fix arbitrary elements
\[
    X,Y,Z\in\fg,X',Y',Z'\in\fg',a'\in\fh'.
\]
We proceed to check these equalities systematically. In essence, establishing \eqref{Eq1}--\eqref{Eq5} relies on lengthy but straightforward computations that combine the results of Lemma~\ref{Lemma:ChainMap1}, Lemma~\ref{Lemma:ChainMap2}, and Lemma~\ref{Lemma:ChainHomotopy}. As illustrative examples, we provide the explicit proofs of \eqref{Eq4} for case (b) and \eqref{Eq5} for case (a), as these represent the most computationally involved cases.

We first establish \eqref{Eq4} for case (b). Applying Lemma~\ref{Lemma:ChainHomotopy} and the formula for $\delta_{d_{\cG[N]}(\cdot)}(\cdot)$ yields
\begin{align*}
    g_{1}(X')\triangleright g_{1}(a')-g_{1}(X'\triangleright'a')&=
    \begin{aligned}[t]
        \MoveEqLeft-(-1)^{|X'|_{\fg'}}H_{\nabla}(d_{\cG[N]}(\delta_{X'}(a')))\\
        &+(-1)^{|X'|_{\fg'}}\delta_{X'}(H_{\nabla}(d_{\cG[N]}(a')))\\
        &+(-1)^{|X'|_{\fg'}}\LB{H_{\nabla}(X'),a'-H_{\nabla}(d_{\cG[N]}(a'))}_{A_{\cG}[N]},
    \end{aligned}\\
    (-1)^{|X'|_{\fg'}|a'|_{\fh'}}g_{2}(d'(a'),X')&=
    \begin{aligned}[t]
        \MoveEqLeft(-1)^{|X'|_{\fg'}|a'|_{\fh'}}\Bigl((I_{\nabla}\circ I_{0})(\Theta_{-H_{\nabla}}^{\id}(d_{\cG[N]}(a'),X'))\\
        &+H_{\nabla}\Bigl(\LB{(J_{\nabla}\circ I_{1})(d_{\cG[N]}(a')),(J_{\nabla}\circ I_{1})(X')}_{\cG[N]}\\
        &-(J_{\nabla}\circ I_{1})\IP{\LB{d_{\cG[N]}(a'),X'}_{\cG[N]}}\Bigr)\Bigr).
    \end{aligned}
\end{align*}
Substituting the expansion
\begin{align*}
    \MoveEqLeft\Theta_{-H_{\nabla}}^{\id}(d_{\cG[N]}(a'),X')\\
    &=
    \begin{aligned}[t]
        &H_{\nabla}\IP{\LB{d_{\cG[N]}(a'),X'}_{\cG[N]}}+(-1)^{(|a'|_{\fh'}+1)|X'|_{\fg'}}\delta_{X'}(H_{\nabla}(d_{\cG[N]}(a')))\\
        &-\LB{a',H_{\nabla}(X')}_{A_{\cG[N]}}+\LB{H_{\nabla}(d_{\cG[N]}(a')),H_{\nabla}(X')}_{A_{\cG[N]}}
    \end{aligned}
\end{align*}
and reducing the terms via repeated applications of Lemma~\ref{Lemma:ChainHomotopy} and Lemma~\ref{Lemma:ChainMap2} produces
\begin{align*}
    \MoveEqLeft(-1)^{|X'|_{\fg'}|a'|_{\fh'}}(I_{\nabla}\circ I_{0})\IP{H_{\nabla}\IP{\LB{d_{\cG[N]}(a'),X'}_{\cG[N]}}}\\
    &=(-1)^{|X'|_{\fg'}}(I_{\nabla}\circ I_{0})(H_{\nabla}(d_{\cG[N]}(\delta_{X'}(a'))))\\
    &=(-1)^{|X'|_{\fg'}}(I_{\nabla}\circ I_{0})(\id_{\fh'}-I_{\nabla}\circ I_{0})(H_{\nabla}(d_{\cG[N]}(\delta_{X'}(a'))))=0,\\
    &\\
    \MoveEqLeft(-1)^{|X'|_{\fg'}|a'|_{\fh'}}H_{\nabla}\IP{\LB{J_{\nabla}(I_{1}(d_{\cG[N]}(a'))),J_{\nabla}(I_{1}(X'))}_{\cG[N]}}\\
    &=
    \begin{aligned}[t]
        \MoveEqLeft-(-1)^{|X'|_{\fg'}}H_{\nabla}(d_{\cG[N]}(\delta_{X'}(a')))+(-1)^{|X'|_{\fg'}}\LB{H_{\nabla}(X'),a'}_{A_{\cG}[N]}\\
        &-(-1)^{|X'|_{\fg'}}I_{\nabla}\IP{I_{0}\IP{\LB{H_{\nabla}(X'),a'}_{A_{\cG}[N]}}}+(-1)^{|X'|_{\fg'}}\delta_{X'}(H_{\nabla}(d_{\cG[N]}(a')))\\
        &-(-1)^{|X'|_{\fg'}}I_{\nabla}(I_{0}(\delta_{X'}(H_{\nabla}(d_{\cG[N]}(a')))))\\
        &-(-1)^{|X'|_{\fg'}}\LB{H_{\nabla}(X'),H_{\nabla}(d_{\cG[N]}(a'))}_{A_{\cG}[N]}\\
        &+(-1)^{|X'|_{\fg'}}I_{\nabla}\IP{I_{0}\IP{\LB{H_{\nabla}(X'),H_{\nabla}(d_{\cG[N]}(a'))}_{A_{\cG}[N]}}},
    \end{aligned}\\
    &\\
    \MoveEqLeft-(-1)^{|X'|_{\fg'}|a'|_{\fh'}}H_{\nabla}\IP{(J_{\nabla}\circ I_{1})\IP{\LB{d_{\cG[N]}(a'),X'}_{\cG[N]}}}\\
    &=
    \begin{aligned}[t]
        \MoveEqLeft-(-1)^{|X'|_{\fg'}|a'|_{\fh'}}H_{\nabla}\IP{\LB{d_{\cG[N]}(a'),X'}_{\cG[N]}}\\
        &+(-1)^{|X'|_{\fg'}|a'|_{\fh'}}(H_{\nabla}\circ d_{\cG[N]}\circ H_{\nabla})\IP{\LB{d_{\cG[N]}(a'),X'}_{\cG[N]}}
    \end{aligned}\\
    &=(-1)^{|X'|_{\fg'}}(I_{\nabla}\circ I_{0})(H_{\nabla}(d_{\cG[N]}(\delta_{X'}(a'))))\\
    &=(-1)^{|X'|_{\fg'}}(I_{\nabla}\circ I_{0})(\id_{\fh'}-I_{\nabla}\circ I_{0})(\delta_{X'}(a'))=0
\end{align*}
Summing these terms immediately recovers \eqref{Eq4}.

Turning to the proof of \eqref{Eq5} for case (a), our goal is to show that
\begin{align*}
    \MoveEqLeft-(-1)^{|X'|_{\fg'}|Z'|_{\fg'}}\delta_{J_{\nabla}(X')}\IP{H_{\nabla}\IP{\LB{J_{\nabla}(Y'),J_{\nabla}(Z')}_{\cG[N]}-J_{\nabla}\IP{\LB{Y',Z'}_{\cG}}}}\\
    &+(-1)^{|X'|_{\fg'}|Z'|_{\fg'}}H_{\nabla}\IP{\LB{J_{\nabla}\IP{\LB{X',Y'}_{\cG}},J_{\nabla}(Z')}_{\cG[N]}-J_{\nabla}\IP{\LB{\LB{X',Y'}_{\cG},Z'}_{\cG}}}\\
    &+c.p.=0.
\end{align*}
By applying the Jacobi identity, this condition simplifies to
\begin{align*}
    \MoveEqLeft-(-1)^{|X'|_{\fg'}|Z'|_{\fg'}}\delta_{J_{\nabla}(X')}\IP{H_{\nabla}\IP{\LB{J_{\nabla}(Y'),J_{\nabla}(Z')}_{\cG[N]}-J_{\nabla}\IP{\LB{Y',Z'}_{\cG}}}}\\
    &+(-1)^{|X'|_{\fg'}|Z'|_{\fg'}}H_{\nabla}\IP{\LB{J_{\nabla}\IP{\LB{X',Y'}_{\cG}},J_{\nabla}(Z')}_{\cG[N]}}+c.p.=0.
\end{align*}
Setting $\tilde{X}=J_{\nabla}(X')$, $\tilde{Y}=J_{\nabla}(Y')$, and $\tilde{Z}=J_{\nabla}(Z')$, it suffices to verify that
\begin{align*}
    \MoveEqLeft-(-1)^{|\tilde{X}|_{\fg}|\tilde{Z}|_{\fg}}\\
    &\delta_{J_{\nabla}(I_{1}(\tilde{X}))}\IP{H_{\nabla}\IP{\LB{J_{\nabla}(I_{1}(\tilde{Y})),J_{\nabla}(I_{1}(\tilde{Z}))}_{\cG[N]}-J_{\nabla}\IP{I_{1}\IP{\LB{\tilde{Y},\tilde{Z}}_{\cG[N]}}}}}\\
    &+(-1)^{|\tilde{X}|_{\fg}|\tilde{Z}|_{\fg}}H_{\nabla}\IP{\LB{J_{\nabla}\IP{I_{1}\IP{\LB{\tilde{X},\tilde{Y}}_{\cG[N]}}},J_{\nabla}(I_{1}(\tilde{Z}))}_{\cG[N]}}+c.p.=0.
\end{align*}
Invoking Lemma~\ref{Lemma:ChainHomotopy} alongside the properties of left and right translations of Lie algebroid sections, we expand the terms as follows:
\begin{align*}
    \MoveEqLeft-(-1)^{|\tilde{X}|_{\fg}|\tilde{Z}|_{\fg}}\delta_{J_{\nabla}(I_{1}(\tilde{X}))}\IP{H_{\nabla}\IP{\LB{J_{\nabla}(I_{1}(\tilde{Y})),J_{\nabla}(I_{1}(\tilde{Z}))}_{\cG[N]}}}+c.p.\\
    &=
    \begin{aligned}[t]
        \MoveEqLeft-(-1)^{|\tilde{X}|_{\fg}|\tilde{Z}|_{\fg}}
        \begin{aligned}[t]
            \delta_{\tilde{X}}\biggl(&H_{\nabla}\IP{\LB{\tilde{Y},\tilde{Z}}_{\cG[N]}}-H_{\nabla}(d_{\cG[N]}(\delta_{\tilde{Y}}(H_{\nabla}(\tilde{Z}))))\\
            &+(-1)^{|\tilde{Y}|_{\fg}|\tilde{Z}|_{\fg}}H_{\nabla}(d_{\cG[N]}(\delta_{\tilde{Z}}(H_{\nabla}(\tilde{Y}))))\\
            &+H_{\nabla}\IP{d_{\cG[N]}\IP{\LB{H_{\nabla}(\tilde{Y}),H_{\nabla}(\tilde{Z})}_{A_{\cG}[N]}}}\biggr)
        \end{aligned}\\
        &+(-1)^{|\tilde{X}|_{\fg}|\tilde{Z}|_{\fg}}
        \begin{aligned}[t]
            \biggl[&H_{\nabla}(\tilde{X}),H_{\nabla}\IP{\LB{\tilde{Y},\tilde{Z}}_{\cG[N]}}-H_{\nabla}(d_{\cG[N]}(\delta_{\tilde{Y}}(H_{\nabla}(\tilde{Z}))))\\
            &+(-1)^{|\tilde{Y}|_{\fg}|\tilde{Z}|_{\fg}}H_{\nabla}(d_{\cG[N]}(\delta_{\tilde{Z}}(H_{\nabla}(\tilde{Y}))))\\
            &+H_{\nabla}\IP{d_{\cG[N]}\IP{\LB{H_{\nabla}(\tilde{Y}),H_{\nabla}(\tilde{Z})}_{A_{\cG}[N]}}}\biggr]_{A_{\cG}[N]}+c.p.,
        \end{aligned}
    \end{aligned}\\
    &\\
    \MoveEqLeft(-1)^{|\tilde{X}|_{\fg}|\tilde{Z}|_{\fg}}\delta_{J_{\nabla}(I_{1}(\tilde{X}))}\IP{H_{\nabla}\IP{J_{\nabla}\IP{I_{1}\IP{\LB{\tilde{Y},\tilde{Z}}_{\cG[N]}}}}}+c.p.\\
    &=
    \begin{aligned}[t]
        \MoveEqLeft(-1)^{|\tilde{X}|_{\fg}|\tilde{Z}|_{\fg}}\delta_{\tilde{X}}\IP{H_{\nabla}\IP{\LB{\tilde{Y},\tilde{Z}}_{\cG[N]}}-(H_{\nabla}\circ d_{\cG[N]}\circ H_{\nabla})\IP{\LB{\tilde{Y},\tilde{Z}}_{\cG[N]}}}\\
        &-(-1)^{|\tilde{X}|_{\fg}|\tilde{Z}|_{\fg}}
        \begin{aligned}[t]
            \biggl[&H_{\nabla}(\tilde{X}),H_{\nabla}\IP{\LB{\tilde{Y},\tilde{Z}}_{\cG[N]}}\\
            &-(H_{\nabla}\circ d_{\cG[N]}\circ H_{\nabla})\IP{\LB{\tilde{Y},\tilde{Z}}_{\cG[N]}}\biggr]_{A_{\cG}[N]}+c.p.,
        \end{aligned}
    \end{aligned}\\
    &\\
    \MoveEqLeft(-1)^{|\tilde{X}|_{\fg}|\tilde{Z}|_{\fg}}H_{\nabla}\IP{\LB{J_{\nabla}\IP{I_{1}\IP{\LB{\tilde{X},\tilde{Y}}_{\cG[N]}}},J_{\nabla}(I_{1}(\tilde{Z}))}_{\cG[N]}}+c.p.\\
    &=(-1)^{|\tilde{X}|_{\fg}|\tilde{Z}|_{\fg}}
    \begin{aligned}[t]
        H_{\nabla}\Biggl(&-d_{\cG[N]}\IP{\delta_{\LB{\tilde{X},\tilde{Y}}_{\cG[N]}}(H_{\nabla}(\tilde{Z}))}\\
        &+(-1)^{|\tilde{X}|_{\fg}|\tilde{Z}|_{\fg}+|\tilde{Y}|_{\fg}|\tilde{Z}|_{\fg}}d_{\cG[N]}\IP{\delta_{\tilde{Z}}\IP{H_{\nabla}\IP{\LB{\tilde{X},\tilde{Y}}_{\cG[N]}}}}\\
        &+d_{\cG[N]}\IP{\LB{H_{\nabla}\IP{\LB{\tilde{X},\tilde{Y}}_{\cG[N]}},H_{\nabla}(\tilde{Z})}_{A_{\cG}[N]}}\Biggr)+c.p.
    \end{aligned}
\end{align*}
Since $\tilde{X}$, $\tilde{Y}$, and $\tilde{Z}$ are projectable, combining this property with Lemma~\ref{Lemma:ChainHomotopy} yields the following identities:
\begin{align*}
    H_{\nabla}(d_{\cG[N]}(\delta_{\tilde{Y}}(H_{\nabla}(\tilde{Z}))))&=\delta_{\tilde{Y}}(H_{\nabla}(\tilde{Z})),\\
    H_{\nabla}(d_{\cG[N]}(\delta_{\tilde{Z}}(H_{\nabla}(\tilde{Y}))))&=\delta_{\tilde{Z}}(H_{\nabla}(\tilde{Y})),\\
    H_{\nabla}\IP{d_{\cG[N]}\IP{\LB{H_{\nabla}(\tilde{Y}),H_{\nabla}(\tilde{Z})}_{A_{\cG}[N]}}}&=\LB{H_{\nabla}(\tilde{Y}),H_{\nabla}(\tilde{Z})}_{A_{\cG}[N]},\\
    (H_{\nabla}\circ d_{\cG[N]}\circ H_{\nabla})\IP{\LB{\tilde{Y},\tilde{Z}}_{\cG[N]}}&=H_{\nabla}\IP{\LB{\tilde{Y},\tilde{Z}}_{\cG[N]}},\\
    H_{\nabla}\IP{d_{\cG[N]}\IP{\delta_{\LB{\tilde{X},\tilde{Y}}_{\cG[N]}}(H_{\nabla}(\tilde{Z}))}}&=\delta_{\LB{\tilde{X},\tilde{Y}}_{\cG[N]}}(H_{\nabla}(\tilde{Z})),\\
    H_{\nabla}\IP{d_{\cG[N]}\IP{\delta_{\tilde{Z}}\IP{H_{\nabla}\IP{\LB{\tilde{X},\tilde{Y}}_{\cG[N]}}}}}&=\delta_{\tilde{Z}}\IP{H_{\nabla}\IP{\LB{\tilde{X},\tilde{Y}}_{\cG[N]}}},
\end{align*}
as well as
\begin{align*}
    \MoveEqLeft H_{\nabla}\IP{d_{\cG[N]}\IP{\LB{H_{\nabla}\IP{\LB{\tilde{X},\tilde{Y}}_{\cG[N]}},H_{\nabla}(\tilde{Z})}_{A_{\cG}[N]}}}\\
    &=\LB{H_{\nabla}\IP{\LB{\tilde{X},\tilde{Y}}_{\cG[N]}},H_{\nabla}(\tilde{Z})}_{A_{\cG}[N]}.
\end{align*}
Finally, \eqref{Eq5} for (a) follows directly by combining the above relations with following two facts:
\begin{align*}
    \delta_{\LB{\tilde{X},\tilde{Y}}_{\cG[N]}}&=\delta_{\tilde{X}}\circ\delta_{\tilde{Y}}-(-1)^{|\tilde{X}|_{\fg}|\tilde{Y}|_{\fg}}\delta_{\tilde{Y}}\circ\delta_{\tilde{X}},\\
    \delta_{\tilde{X}}\IP{\LB{H(\tilde{Y}),H(\tilde{Z})}_{A_{\cG}[N]}}&=
    \begin{aligned}[t]
        \MoveEqLeft\LB{\delta_{\tilde{X}}(H(\tilde{Y})),H(\tilde{Z})}_{A_{\cG}[N]}\\
        &+(-1)^{|\tilde{X}|_{\fg}|\tilde{Y}|_{\fg}}\LB{H(\tilde{Y}),\delta_{\tilde{X}}(H(\tilde{Z}))}_{A_{\cG}[N]}.
    \end{aligned}
\end{align*}
\end{proof}

We are now in a position to explicitly describe the procedure for transferring quasi-Poisson structures. Suppose we are given a quasi-Poisson structure $(\pi_{\cG},\chi_{\cG})$ on $\cG\rras M$. Then, the structure
\[
    \chi_{\cG}\oplus\pi_{\cG}\in(\Sigma^{\bullet}(A_{\cG})[1])_{1}\oplus(\cT_{\mult}^{\bullet}\cG)_{1}
\]
is transferred to the Maurer-Cartan element
\begin{align*}
    \MoveEqLeft g_{1}(\chi_{\cG}\oplus\pi_{\cG})+\frac{1}{2}g_{2}(\chi_{\cG}\oplus\pi_{\cG},\chi_{\cG}\oplus\pi_{\cG})\\
    &=\IP{ I_{\nabla}(\chi_{\cG})+\frac{1}{2}g_{2}(\pi_{\cG},\pi_{\cG}) }\oplus J_{\nabla}(\pi_{\cG})\\
    &=\IP{I_{\nabla}(\chi_{\cG})+\frac{1}{2}H_{\nabla}\IP{\LB{J_{\nabla}(\pi_{\cG}),J_{\nabla}(\pi_{\cG})}_{\cG[N]}-J_{\nabla}\IP{\LB{\pi_{\cG},\pi_{\cG}}_{\cG}}}}\oplus J_{\nabla}(\pi_{\cG})\\
    &=\IP{I_{\nabla}(\chi_{\cG})-H_{\nabla}\IP{J_{\nabla}(d_{\cG}(\chi_{\cG}))}+\frac{1}{2}H_{\nabla}\IP{\LB{J_{\nabla}(\pi_{\cG}),J_{\nabla}(\pi_{\cG})}_{\cG[N]}}}\oplus J_{\nabla}(\pi_{\cG})
\end{align*}
in the graded Lie $2$-algebra
\[
    \IP{\Sigma^{\bullet}(A_{\cG}[N])_{\Proj}[1]\oplus\cT_{\mult}^{\bullet}\cG[N]_{\Proj},d_{\cG[N]},-\LB{\cdot,\cdot}_{\cG[N]},\triangleright_{\cG[N]}}.
\]
Consequently, by applying Lemma~\ref{Lemma:ChainMap1}, Lemma~\ref{Lemma:ChainMap2}, and Lemma~\ref{Lemma:ChainHomotopy}, we deduce that the transferred quasi-Poisson structure on $\cG[N]\rras N$ is precisely given by
\begin{align*}
    &\IP{J_{\nabla}(\pi_{\cG}),I_{\nabla}(\chi_{\cG})-H_{\nabla}(J_{\nabla}(d_{\cG}(\chi_{\cG})))+\frac{1}{2}H_{\nabla}\IP{\LB{J_{\nabla}(\pi_{\cG}),J_{\nabla}(\pi_{\cG})}_{\cG[N]}}}\\
    &\qquad=\IP{J_{\nabla}(\pi_{\cG}),I_{\nabla}(\chi_{\cG})+\frac{1}{2}H_{\nabla}\IP{\LB{J_{\nabla}(\pi_{\cG}),J_{\nabla}(\pi_{\cG})}_{\cG[N]}}}.
\end{align*}
Conversely, suppose we are given a quasi-Poisson structure $(\pi_{\cG[N]},\chi_{\cG[N]})$ on $\cG[N]\rras N$. Then, the structure
\[
    \chi_{\cG[N]}\oplus\pi_{\cG[N]}\in(\Sigma^{\bullet}(A_{\cG}[N])[1])_{1}\oplus(\cT_{\mult}^{\bullet}\cG[N])_{1}
\]
is transferred to the Maurer-Cartan element
\begin{align*}
    \MoveEqLeft g_{1}(\chi_{\cG[N]}\oplus\pi_{\cG[N]})+\frac{1}{2}g_{2}(\chi_{\cG[N]}\oplus\pi_{\cG[N]},\chi_{\cG[N]}\oplus\pi_{\cG[N]})\\
    &=\IP{I_{\nabla}(I_{0}(\chi_{\cG[N]}))+\frac{1}{2}g_{2}(\pi_{\cG[N]},\pi_{\cG[N]})}\oplus J_{\nabla}(I_{1}(\pi_{\cG[N]}))\\
    &=
    \begin{aligned}[t]
        \biggl(&I_{\nabla}(I_{0}(\chi_{\cG[N]}))+\frac{1}{2}\Bigl( (I_{\nabla}\circ I_{0})\IP{\Theta_{-H_{\nabla}}^{\id}(\pi_{\cG[N]},\pi_{\cG[N]})}\\
        &+H_{\nabla}\IP{\LB{(J_{\nabla}\circ I_{1})(\pi_{\cG[N]}),(J_{\nabla}\circ I_{1})(\pi_{\cG[N]})}_{\cG[N]}}\\
        &-H_{\nabla}\IP{(J_{\nabla}\circ I_{1})\IP{\LB{\pi_{\cG[N]},\pi_{\cG[N]}}_{\cG[N]}}}\Bigr)\biggr)\oplus J_{\nabla}(I_{1}(\pi_{\cG[N]}))
    \end{aligned}\\
    &=
    \begin{aligned}[t]
        \biggl(&I_{\nabla}\IP{I_{0}\IP{\chi_{\cG[N]}-\delta_{\pi_{\cG[N]}}(H_{\nabla}(\pi_{\cG[N]}))}}\\
        &+\frac{1}{2}\Bigl((I_{\nabla}\circ I_{0}\circ H_{\nabla})\IP{\LB{\pi_{\cG[N]},\pi_{\cG[N]}}_{\cG[N]}}\\
        &\qquad+(I_{\nabla}\circ I_{0})\IP{\LB{H_{\nabla}(\pi_{\cG[N]}),H_{\nabla}(\pi_{\cG[N]})}_{A_{\cG}[N]}}\\
        &\qquad+H_{\nabla}\IP{\LB{(J_{\nabla}\circ I_{1})(\pi_{\cG[N]}),(J_{\nabla}\circ I_{1})(\pi_{\cG[N]})}_{\cG[N]}}\\
        &\qquad-(H_{\nabla}\circ J_{\nabla}\circ I_{1})\IP{\LB{\pi_{\cG[N]},\pi_{\cG[N]}}_{\cG[N]}}\Bigr)\biggr)\oplus J_{\nabla}(I_{1}(\pi_{\cG[N]}))
    \end{aligned}
\end{align*}
in the graded Lie $2$-algebra
\[
    \IP{\Sigma^{\bullet}(A_{\cG}[N])_{\Proj}[1]\oplus\cT_{\mult}^{\bullet}\cG[N]_{\Proj},d_{\cG[N]},-\LB{\cdot,\cdot}_{\cG[N]},\triangleright_{\cG[N]}}.
\]
By Lemma~\ref{Lemma:ChainHomotopy}, we have
\begin{align*}
    \MoveEqLeft \pr_{0}\IP{H_{\nabla}\IP{\LB{(J_{\nabla}\circ I_{1})(\pi_{\cG[N]}),(J_{\nabla}\circ I_{1})(\pi_{\cG[N]})}_{\cG[N]}}}\\
    &=\pr_{0}\IP{(H_{\nabla}\circ J_{\nabla}\circ I_{1})\IP{\LB{\pi_{\cG[N]},\pi_{\cG[N]}}_{\cG[N]}}}=0.
\end{align*}
Therefore, the transferred quasi-Poisson structure on $\cG\rras M$ simplifies to
\begin{align*}
    &\begin{aligned}[t]
        \biggl(&I_{1}(\pi_{\cG[N]}),I_{0}\IP{\chi_{\cG[N]}-\delta_{\pi_{\cG[N]}}\IP{H_{\nabla}(\pi_{\cG[N]})}}\\
        &+\frac{1}{2}\IP{I_{0}\IP{H_{\nabla}(\LB{\pi_{\cG[N]},\pi_{\cG[N]}}_{\cG[N]})}+I_{0}\IP{\LB{H_{\nabla}(\pi_{\cG[N]}),H_{\nabla}(\pi_{\cG[N]})}_{A_{\cG}[N]}}}\biggr)
    \end{aligned} \\
    &=
    \begin{aligned}[t]
        \biggl(I_{1}(\pi_{\cG[N]}),&I_{0}\IP{\chi_{\cG[N]}-\delta_{\pi_{\cG[N]}}\IP{H_{\nabla}(\pi_{\cG[N]})}+H_{\nabla}(d_{\cG[N]}(\chi_{\cG[N]}))}\\
        &+\frac{1}{2}I_{0}\IP{\LB{H_{\nabla}(\pi_{\cG[N]}),H_{\nabla}(\pi_{\cG[N]})}_{A_{\cG}[N]}}\biggr)
    \end{aligned}\\
    &=
    \begin{aligned}[t]
        \biggl(I_{1}(\pi_{\cG[N]}),&I_{0}\IP{\chi_{\cG[N]}-\delta_{\pi_{\cG[N]}}\IP{H_{\nabla}(\pi_{\cG[N]})}}\\
        &+\frac{1}{2}I_{0}\IP{\LB{H_{\nabla}(\pi_{\cG[N]}),H_{\nabla}(\pi_{\cG[N]})}_{A_{\cG}[N]}}\biggr).
    \end{aligned}\\
\end{align*}
Combining the above explicit constructions with \cite[Lemma~3.8]{BCLX22}, we obtain the following theorem:

\begin{Thm}\label{Thm:MoritaTransferOfQuasiPoissonStructures}
\begin{enumerate}[label=(\alph*), leftmargin=*]
    \item Assume that $(\cG\rras M,\pi_{\cG},\chi_{\cG})$ is a quasi-Poisson groupoid, and define
    \[
        (\pi_{\cG[N]},\chi_{\cG[N]})=\IP{J_{\nabla}(\pi_{\cG}),I_{\nabla}(\chi_{\cG})+\frac{1}{2}H_{\nabla}\IP{\LB{J_{\nabla}(\pi_{\cG}),J_{\nabla}(\pi_{\cG})}_{\cG[N]}}}.
    \]
    Then, $(\cG[N]\rras N,\pi_{\cG[N]},\chi_{\cG[N]})$ is a quasi-Poisson groupoid with $\pi_{\cG[N]}$ and $\pi_{\cG}$ being $\Phi$-related, and $\chi_{\cG[N]}$ and $\chi_{\cG}$ being $\tilde{\phi}$-related.
    \item Assume that $(\cG[N]\rras N,\pi_{\cG[N]},\chi_{\cG[N]})$ is a quasi-Poisson groupoid, and define
    \begin{align*}
        (\pi_{\cG},\chi_{\cG})=
        \begin{aligned}[t]
            \biggl(I_{1}(\pi_{\cG[N]}),&I_{0}\IP{\chi_{\cG[N]}-\delta_{\pi_{\cG[N]}}(H_{\nabla}(\pi_{\cG[N]}))}\\
            &+\frac{1}{2}I_{0}\IP{\LB{H_{\nabla}(\pi_{\cG[N]}),H_{\nabla}(\pi_{\cG[N]})}_{A_{\cG}[N]}}\biggr).
        \end{aligned}
    \end{align*}
    Then, $(\cG\rras M,\pi_{\cG},\chi_{\cG})$ is a quasi-Poisson groupoid. Furthermore, by setting $T=-H_{\nabla}(\pi_{\cG[N]})\in\Gamma(\wedge^{2}A_{\cG}[N])$, we see that $(\pi_{\cG[N]})_{T}$ is $\Phi$-related to $\pi_{\cG}$, and $(\chi_{\cG[N]})_{T}$ is $\tilde{\phi}$-related to $\chi_{\cG}$, where
    \[
        (\pi_{\cG[N]})_{T}=\pi_{\cG[N]}+d_{\cG[N]}(T)\quad\text{and}\quad(\chi_{\cG[N]})_{T}=\chi_{\cG[N]}+\delta_{\pi_{\cG[N]}}(T)+\frac{1}{2}\LB{T,T}_{A_{\cG}[N]}.
    \]
\end{enumerate}
\end{Thm}

\begin{Remark}
The explicit transfer constructions developed above appear to depend a priori on the choice of the connection $\nabla$ and the local sections $\{\sigma_{i}\colon U_{i}\to N\}_{i\in I}$. However, up to gauge equivalence, such dependencies vanish. To see this, let $\text{Def}(L)$ denote the moduli space of Maurer-Cartan elements in a graded Lie $2$-algebra $L$ modulo gauge equivalence. The morphisms of graded Lie $2$-algebras constructed in Lemma~\ref{Lemma:MorphismsBetweenGradedLie2AlgebrasAndHomotopy} induce well-defined maps between these moduli spaces:
\begin{align*}
    \tilde{g}&\colon\text{Def}(\Sigma^{\bullet}(A_{\cG})[1]\oplus\cT_{\mult}^{\bullet}\cG)\to\text{Def}(\Sigma^{\bullet}(A_{\cG}[N])_{\Proj}[1]\oplus\cT_{\mult}^{\bullet}\cG[N]_{\Proj}),\\
    \tilde{g}'&\colon\text{Def}(\Sigma^{\bullet}(A_{\cG}[N])[1]\oplus\cT_{\mult}^{\bullet}\cG[N])\to\text{Def}(\Sigma^{\bullet}(A_{\cG}[N])_{\Proj}[1]\oplus\cT_{\mult}^{\bullet}\cG[N]_{\Proj}).
\end{align*}
Simultaneously, the pairs $(\pr_{0},\pr_{1})$ and $(i_{0},i_{1})$ induce the maps
\begin{align*}
    &\tilde{\pr}\colon\text{Def}(\Sigma^{\bullet}(A_{\cG}[N])_{\Proj}[1]\oplus\cT_{\mult}^{\bullet}\cG[N]_{\Proj})\to\text{Def}(\Sigma^{\bullet}(A_{\cG})[1]\oplus\cT_{\mult}^{\bullet}\cG),\\
    &\tilde{i}\colon\text{Def}(\Sigma^{\bullet}(A_{\cG}[N])_{\Proj}[1]\oplus\cT_{\mult}^{\bullet}\cG[N]_{\Proj})\to\text{Def}(\Sigma^{\bullet}(A_{\cG}[N])[1]\oplus\cT_{\mult}^{\bullet}\cG[N])
\end{align*}
Using Lemma~\ref{Lemma:MorphismsBetweenGradedLie2AlgebrasAndHomotopy}, we obtain that these induced maps satisfy
\[
    \tilde{g}=\tilde{\pr}^{-1}\quad\text{and}\quad\tilde{g}'=\tilde{i}^{-1}.
\]
Since the maps $\tilde{\pr}$ and $\tilde{i}$ are intrinsically defined and independent of any choices of connections or local sections, their inverses $\tilde{g}$ and $\tilde{g}'$ are independent of these choices as well. Consequently, up to gauge equivalence, the transferred quasi-Poisson structures are independent of any choices of connections or local sections. See also \cite[Appendix~A]{BCLX22} for a discussion of this independence.
\end{Remark}

\begin{Remark}
In light of the discussions on non-degeneracy in \cite[Section~6.2]{BCLX22} (a property which is invariant under their notion of Morita equivalence of quasi-Poisson groupoids), and drawing upon the discussions in \cite[Section~4.2]{BIS09}, one can obtain that the explicit transfer procedure derived in Theorem~\ref{Thm:MoritaTransferOfQuasiPoissonStructures} is compatible with the non-degenerate case. Namely, it restricts to the Morita transfer of quasi-symplectic structures (which are also referred to as twisted presymplectic structures in the literature, e.g., \cite{BCWZ04}).
\end{Remark}

\bibliographystyle{halpha}

\def\polhk#1{\setbox0=\hbox{#1}{\ooalign{\hidewidth
  \lower1.5ex\hbox{`}\hidewidth\crcr\unhbox0}}} \def\cprime{$'$}

\end{document}